\documentclass[11pt]{amsart}
\usepackage[a4paper,left=0.8in,right=0.8in,top=0.75in,bottom=0.75in]{geometry}

\usepackage{amsmath,amssymb,amsthm,mathtools}
\usepackage[dvipsnames]{xcolor}
\usepackage{graphicx,booktabs,array,enumitem}
\usepackage[colorlinks=true,linkcolor=MidnightBlue,citecolor=MidnightBlue,urlcolor=MidnightBlue]{hyperref}

\theoremstyle{plain}
\newtheorem{theorem}{Theorem}[section]
\newtheorem{proposition}[theorem]{Proposition}
\newtheorem{lemma}[theorem]{Lemma}
\newtheorem{corollary}[theorem]{Corollary}
\theoremstyle{definition}
\newtheorem{definition}[theorem]{Definition}

\theoremstyle{remark}
\newtheorem{remark}[theorem]{Remark}
\numberwithin{equation}{section}
\numberwithin{table}{section}
\numberwithin{figure}{section}
\newcommand{\R}{\mathbb{R}}
\newcommand{\RN}{\mathbb{R}^N}
\newcommand{\dd}{\mathop{}\!\mathrm{d}}
\newcommand{\sgn}{\operatorname{sgn}}
\newcommand{\erfc}{\operatorname{erfc}}
\newcommand{\Dom}{\mathcal{D}}

\newcommand{\Aa}{\mathcal A_\alpha}
\newcommand{\norm}[1]{\lVert #1\rVert}

\begin{document}

\title[Explicit kernels and exit laws under stable subordination]{Explicit kernels and exit laws for skew Brownian semigroups under $\alpha$-stable subordination}

\author{Ezzedine Mliki}
\address{Department of Mathematics, College of Science, Imam Abdulrahman Bin Faisal University, P.O. Box 1982, 31441 Dammam, Saudi Arabia}
\address{Basic and Applied Scientific Research Center, Imam Abdulrahman Bin Faisal University, P.O. Box 1982, 31441 Dammam, Saudi Arabia}
\email{ermliki@iau.edu.sa}


\begin{abstract}
We subordinate the semigroup of multidimensional skew Brownian motion across a hyperplane by a one-sided $\alpha$-stable subordinator. The subordinated kernel is a fractional heat kernel minus a reflected term. It satisfies two-sided stable bounds, is Lipschitz across the hyperplane, and keeps the transmission condition of the original operator. The original semigroup is in general not a contraction on $L^2(\mathbb{R}^N)$, but both semigroups are symmetric Markov contractions on an explicit weighted space, on which the new generator is $-(-A)^\alpha$, where $A$ is the original generator. In the transient case $N>2\alpha$ the Green kernel is explicit, and every potential of the subordinated semigroup is the integral of a unique exit law, given by the time derivative of the kernel. Existence and uniqueness of such an exit law are known in general; the explicit kernel gives a formula for it, its continuity in time and a pointwise bound. Nonzero square-integrable excessive functions exist only when $N>4\alpha$, and their exit laws are subordinates of exit laws of the original semigroup.
\end{abstract}

\maketitle

\section{Introduction}\label{sec:intro}
Diffusions with a singular drift concentrated on a hypersurface model transport across permeable membranes, layered media and interfaces between materials with different diffusive properties. The prototype is the operator
\begin{equation}\label{eq:L}
  L = \Delta - 2q\,\delta_S\,\partial_{x_N}, \qquad |q|\le 1,
\end{equation}
on $\RN$, where $\delta_S$ is the surface measure of the hyperplane $S=\{x_N=0\}$. Here $\partial_{x_N}=e_N\cdot\nabla$, with $e_N=(0,\dots,0,1)$, is the derivative normal to $S$, so the first-order term of $L$ is $b\cdot\nabla$ with the singular drift vector $b=-2q\,\delta_S\,e_N$. As in \cite{MM26a}, $L$ is understood through its fundamental solution \eqref{eq:Gq}, or equivalently through the transmission condition \eqref{eq:TC}; in \cite{MM26a,TZ16} the drift in \eqref{eq:L} is written with the opposite sign, see the comment after \eqref{eq:TC}. Such ``generalized drifts'' were introduced by Portenko \cite{Por79a,Por79b,Por90}, and the fundamental solution of $\partial_t-L$ was computed by Mastrangelo and Talbi \cite{MT90}. In the normal direction the associated process is a skew Brownian motion \cite{IM65,Wal78,HS81,Lej06}, and $L$ is equivalent to a transmission problem across $S$. We call the semigroup generated by $L$ the \emph{skew Brownian semigroup}. Stochastic partial differential equations driven by $L$ were studied by Tudor and Zili \cite{TZ16}. Majdoub and Mliki \cite{MM26a} established the Feller and $L^p$ theory of this semigroup and proved that the Fujita exponent of $\partial_t u = Lu+|u|^{p-1}u$ is the classical one, $1+2/N$.

The parameter $q$ measures the asymmetry of the interface. For $q>0$, a path that reaches $S$ enters the half-space $\{x_N<0\}$ with probability $\frac{1+q}2$ and the half-space $\{x_N>0\}$ with probability $\frac{1-q}2$; for $q<0$ the roles are exchanged. For $q=0$ there is no interface and $L=\Delta$, while for $|q|=1$ the paths that reach $S$ always enter the same half-space.

Bochner subordination \cite{Boc49,Boc55} replaces the time of a Markov process by an independent increasing L\'evy process. When the subordinator is one-sided $\alpha$-stable, $\alpha\in(0,1)$, the generator of the subordinated semigroup is the fractional power $-(-A)^\alpha$ of the original generator $A$ \cite{Phi52,SSV12}. For instance, the heat semigroup becomes the semigroup $e^{-t(-\Delta)^\alpha}$ of the fractional Laplacian \cite{Kwa17}. For the probabilistic representation see \cite[Section~32]{Sat99} and \cite[Section~3.3]{App09}, and for the long-time behavior of evolution equations under random time changes see \cite{AAAMM25,KKdS20,KKdS21,MM26b}.

Other models combine stable jumps with an interface. Podolynny and Portenko \cite{PP95} construct multidimensional stable processes with a locally unbounded drift. In \cite{OP14}, Osypchuk and Portenko perturb the generator of a symmetric stable process by a pseudo-differential operator concentrated on $S$; the resulting semigroup has an explicit kernel but does not preserve positivity. In \cite{OP17} they construct killing and delaying membranes on a hyperplane. Iksanov and Pilipenko \cite{IP23} define a one-dimensional skew stable L\'evy process, for index in $(1,2)$, which solves a stochastic differential equation with a local time term at $0$.

The process studied here is different: it is the skew Brownian motion $Z$ run with an independent stable clock, $Y_t=Z_{\eta^\alpha_t}$ (Section~\ref{subsec:Y}). It is defined in every dimension and for every $\alpha\in(0,1)$, so its jumps have index $2\alpha\in(0,2)$. It is a pure-jump Markov process, symmetric with respect to $m_q(\dd x)=(1-q\sgn x_N)\dd x$, with an explicit transition density, and the interface acts on it only through the intensity of its jumps, not through a local time on $S$ (Remark~\ref{rem:jumps}). It is a simple model of L\'evy flights in an inhomogeneous medium \cite{BrG03}.

Exit laws of a semigroup $P$ are families $(\varphi_t)_{t>0}$ satisfying $P_s\varphi_t=\varphi_{s+t}$; they represent excessive functions as integrals. Their link with potentials goes back to Dynkin \cite{Dyn82} and Fitzsimmons--Getoor \cite{FG88}; see also \cite{DM87,Hm92,Hm93,Bac01}. Hmissi and Mliki \cite{HM10} showed that, for subordinators that are continuously differentiable in total variation ($\mathcal C^1$-subordinators), every pseudo-potential $h$ of a subordinated sub-Markovian \emph{contraction} semigroup $P^\beta$ on a space $L^2(m)$, with $P^\beta_th\to0$ as $t\to\infty$, is the integral of a unique exit law, given by an explicit formula. Subordinators with complete Bernstein functions are treated in \cite{HMe08}, exit laws of $C_0$-semigroups on Banach spaces in \cite{HMM09}, and fractional powers of semidynamical systems in \cite{HMM07}. The question of when an exit law of a subordinated semigroup is the subordinate of an exit law of the original semigroup is studied in \cite{MeM10,HMa11}.

\medskip
\noindent\textbf{Aim and main results.}
We subordinate the skew Brownian semigroup $T(t)=e^{tL}$ by the stable subordinator $\eta^\alpha$ and study the resulting semigroup $T^\alpha(t)$. Our main results are the following.
\begin{enumerate}[label=(\roman*),leftmargin=2em]
\item \emph{A weighted framework} (Lemma~\ref{lem:weighted}, Proposition~\ref{prop:nondiss} and Theorem~\ref{thm:generator}). For $0<|q|<1$, $T(t)$ is not a contraction on $L^1(\RN)$ or on $L^2(\RN)$, so the results of \cite{HM10} do not apply there. It is a symmetric Markov contraction semigroup on $L^2(m_q)$, where the generator of $T^\alpha$ is $-(-A)^\alpha$, with $A$ the generator of $T$.
\item \emph{An explicit kernel} (Theorem~\ref{thm:kernel} and Proposition~\ref{prop:interface}). The kernel of $T^\alpha(t)$ is the fractional heat kernel minus a reflected term. It satisfies two-sided stable bounds, is Lipschitz across $S$, and satisfies the transmission condition of $L$, although the generator of $T^\alpha$ is nonlocal.
\item \emph{Exit laws in $L^2(m_q)$} (Theorem~\ref{thm:exit}, Proposition~\ref{prop:scope} and Corollary~\ref{cor:subexit}). Every nonnegative excessive function $h\in L^2(m_q)$ of $T^\alpha$ is the integral of a unique exit law $\psi_t=(-A)^\alpha T^\alpha(t)h$, which is the subordinate of an exit law of $T$. Such functions $h\neq0$ exist if and only if $N>4\alpha$.
\item \emph{Exit laws of all potentials} (Proposition~\ref{prop:green} and Theorem~\ref{thm:exitpw}). For $N>2\alpha$ the Green kernel is explicit, and every purely excessive function of $T^\alpha$ is the integral of a unique exit law with kernel $-\partial_tG^\alpha_q$, where $G^\alpha_q$ is the kernel of $T^\alpha$. This includes the range $2\alpha<N\le4\alpha$, where the $L^2$ theory is empty.
\end{enumerate}

Some of these results are applications of general theory made possible by the weighted framework (i): the kernel \eqref{eq:Galpha} follows from \eqref{eq:Gq} by linearity, the generator is identified by Phillips' theorem, and Theorem~\ref{thm:exit} is \cite[Theorem~2.3]{HM10} for $P=T$ and $\beta=\eta^\alpha$, to which we add the norm bound and the kernel form (see also Remark~\ref{rem:abstract}). The existence and uniqueness of the exit law in Theorem~\ref{thm:exitpw} are also known: by \cite{Hm92}, if the kernels of a semigroup have densities with respect to an excessive reference measure, then every a.e.\ finite purely excessive function is represented by a unique exit law; see also \cite{Bac01}. The following results use the explicit kernel and do not follow from the general theory: the behavior of the kernel at the interface (Proposition~\ref{prop:interface}), the characterization $N>4\alpha$ of the dimensions where the $L^2$ theory is not empty (Proposition~\ref{prop:scope}), and, in Theorem~\ref{thm:exitpw}, the explicit formula for the exit law, its regularity in $t$ and its pointwise bound, which rest on the bound $|\partial_tG^\alpha_q|\le C\,t^{-1}G^\alpha_q$ of Lemma~\ref{lem:grad}.

Section~\ref{sec:prelim} collects the facts on the skew Brownian semigroup, stable subordinators and exit laws that we need. Section~\ref{sec:sub} studies the kernel and the generator of $T^\alpha$, and Section~\ref{sec:exit} its Green kernel and exit laws. Section~\ref{sec:examples} treats $\alpha=\frac12$ and the subordinated process, and Section~\ref{sec:concl} contains concluding remarks and two open problems.

\section{Preliminaries}\label{sec:prelim}
\subsection{The operator \texorpdfstring{$L$}{L} and its semigroup}
Let $\RN$ be partitioned by the hyperplane $S=\{x_N=0\}$. For $x\in\RN$ we write $x=(\tilde x,x_N)$ with $\tilde x\in\R^{N-1}$. For $x,y\in\RN$ we also set
\begin{equation}\label{eq:R}
  R(x,y):=\bigl(\tilde x-\tilde y,\ |x_N|+|y_N|\bigr)\in\RN,\qquad |R(x,y)|\ge|x-y|.
\end{equation}
The inequality holds because $|x_N|+|y_N|\ge|x_N-y_N|$, with equality when $x_N$ and $y_N$ have opposite signs or one of them vanishes. Let
\[
  g(z,t)=(4\pi t)^{-N/2}e^{-|z|^2/(4t)},\qquad z\in\RN,\ t>0,
\]
be the heat kernel. By \cite[Theorem~2.1]{MM26a} (see also \cite{MT90} and \cite[Theorem~1]{TZ16}), the fundamental solution of $\partial_t-L$ is
\begin{equation}\label{eq:Gq}
  G_q(x,y,t)=g(x-y,t)-q\sgn(y_N)\,g\bigl(R(x,y),t\bigr),\qquad x,y\in\RN,\ t>0,
\end{equation}
where $\sgn(0)=0$. The family $(T(t))_{t\ge0}$ defined by $T(0)=I$ and
\begin{equation}\label{eq:T}
  T(t)\phi(x)=\int_{\RN}G_q(x,y,t)\phi(y)\dd y,\qquad t>0,
\end{equation}
is a Feller semigroup on $C_0(\RN)$ and a bounded $C_0$-semigroup on $L^p(\RN)$, $1\le p<\infty$ \cite[Proposition~2.7]{MM26a}. We call it the \emph{skew Brownian semigroup}. It is the transition semigroup of the multidimensional skew Brownian motion with respect to $S$, whose normal component is a one-dimensional skew Brownian motion \cite{HS81,Lej06}.

The following properties are proved in \cite[Proposition~2.3]{MM26a}.
\begin{enumerate}[label=(P\arabic*),leftmargin=2.6em]
\item Two-sided Gaussian comparison: $(1-|q|)\,g(x-y,t)\le G_q(x,y,t)\le(1+|q|)\,g(x-y,t)$.
\item Normalization in the forward variable: $\int_{\RN}G_q(x,y,t)\dd y=1$.
\item Mass in the backward variable: $\displaystyle\int_{\RN}G_q(x,y,t)\dd x=1-q\sgn(y_N)\erfc\Bigl(\frac{|y_N|}{2\sqrt t}\Bigr)$.
\item Chapman--Kolmogorov identity: $\int_{\RN}G_q(x,z,t)G_q(z,y,s)\dd z=G_q(x,y,t+s)$ \cite[Proposition~2.6]{MM26a}.
\end{enumerate}
Properties (P1)--(P3) are immediate from \eqref{eq:Gq}. Since $g$ is radially decreasing and $|R(x,y)|\ge|x-y|$, we have $0\le g(R(x,y),t)\le g(x-y,t)$, which gives (P1). For fixed $x$, the map $y\mapsto R(x,y)$ sends each half-space $\{\pm y_N>0\}$ onto $\{z_N>|x_N|\}$ and preserves the Lebesgue measure, so the reflected term integrates to $0$ in $y$, which gives (P2). Integrating it first in $\tilde x$ and then in $x_N$ gives (P3). By (P1) and (P2), $T(t)$ is positive and conservative.

The strong continuity of $T$ on $L^p(\RN)$, $1\le p<\infty$, also follows directly from (P1) and (P2), in every dimension $N\ge1$. Since $T(t)f(x)-f(x)=\int_{\RN}G_q(x,y,t)\bigl(f(y)-f(x)\bigr)\dd y$, Minkowski's inequality gives
\[
  \norm{T(t)f-f}_{L^p}\le(1+|q|)\int_{\RN}g(z,t)\,\norm{f(\cdot-z)-f}_{L^p}\dd z\longrightarrow0\qquad(t\downarrow0),
\]
because translations are continuous in $L^p(\RN)$. The same estimate holds in the supremum norm for $f\in C_0(\RN)$.

By (P3), the kernel is not symmetric in $L^2(\RN,\dd x)$. Symmetry is restored in a weighted space. For $|q|\le1$ let
\begin{equation}\label{eq:weight}
  w_q(x):=1-q\sgn(x_N),\qquad m_q(\dd x):=w_q(x)\dd x .
\end{equation}
For $|q|<1$ we have $1-|q|\le w_q\le1+|q|$, so $L^p(m_q)=L^p(\RN)$ as sets with equivalent norms. For $q=1$, the measure $m_1$ vanishes on $\{x_N>0\}$, and for $x_N,y_N<0$ the kernel $G_1(x,y,t)=g(x-y,t)+g(x-\bar y,t)$, with $\bar y=(\tilde y,-y_N)$, is the Neumann heat kernel of $\{x_N<0\}$; the case $q=-1$ is symmetric. Thus, for $|q|=1$, $T$ acts on $L^p(m_q)$ as the semigroup of reflected Brownian motion in a half-space; functions in $L^p(m_q)$ are then extended by $0$ to $\{w_q=0\}$. Results that need equivalent norms are stated for $|q|<1$.

\begin{lemma}\label{lem:weighted}
Let $|q|\le1$ and $t>0$. Then:
\begin{enumerate}[label=\textup{(\alph*)}]
\item $w_q(x)\,G_q(x,y,t)=w_q(y)\,G_q(y,x,t)$ for all $x,y\notin S$;
\item $\int_{\RN}w_q(x)G_q(x,y,t)\dd x=w_q(y)$ for all $y\notin S$, i.e. $m_q$ is an invariant measure for $T$;
\item for every $1\le p\le\infty$, $T(t)$ is a contraction on $L^p(m_q)$;
\item for $|q|<1$, $(T(t))_{t\ge0}$ is a strongly continuous, symmetric, sub-Markovian contraction semigroup on $L^2(m_q)$. Its generator $A$ is self-adjoint and nonpositive on $L^2(m_q)$.
\end{enumerate}
\end{lemma}

\begin{proof}
(a) If $x_N$ and $y_N$ have the same sign, then $w_q(x)=w_q(y)$, and $G_q(x,y,t)$ is symmetric in $(x,y)$, since $|x-y|$ and $|R(x,y)|$ are. If they have opposite signs, then $|R(x,y)|=|x-y|$, so $G_q(x,y,t)=w_q(y)\,g(x-y,t)$, and both sides are equal to $w_q(x)w_q(y)\,g(x-y,t)$.

(b) We integrate (a) in $x$ and use (P2).

(c) For $p=\infty$, the claim follows from (P2) and the positivity of $G_q$. Now let $1\le p<\infty$. Since $G_q(x,\cdot,t)$ is a probability density by (P2), Jensen's inequality gives
\[
  |T(t)f(x)|^p\le\int_{\RN}G_q(x,y,t)|f(y)|^p\dd y .
\]
We multiply by $w_q(x)$ and integrate in $x$. Then Tonelli's theorem and (b) give
\[
  \int_{\RN}|T(t)f|^p\dd m_q\le\int_{\RN}\Bigl(\int_{\RN}w_q(x)G_q(x,y,t)\dd x\Bigr)|f(y)|^p\dd y=\int_{\RN}|f(y)|^pw_q(y)\dd y .
\]

(d) By (a), $T(t)$ is symmetric in $L^2(m_q)$. The semigroup $T$ is strongly continuous on $L^2(\RN)$, as shown after (P4), hence also on $L^2(m_q)$, since the two norms are equivalent. By (c), and since $T$ is positive and conservative, $T$ is a symmetric sub-Markovian contraction semigroup on $L^2(m_q)$. The generator of such a semigroup is self-adjoint and nonpositive.
\end{proof}

Part~(d) places the skew Brownian semigroup in the framework of \cite{HM10}. The generator $A$ is the realization of $L$ in $L^2(m_q)$: away from $S$ it acts as the Laplacian (Lemma~\ref{lem:domain}(a)), and the drift is encoded in the transmission condition across $S$, namely $u$ is continuous and
\begin{equation}\label{eq:TC}
  (1-q)\,\partial_{x_N}u(\tilde x,0^+)=(1+q)\,\partial_{x_N}u(\tilde x,0^-),
\end{equation}
that is, the flux $w_q\,\partial_{x_N}u$ is continuous across $S$; see Lemma~\ref{lem:domain}(b) for $N=1$. Equivalently, $L$ has the divergence form $L=w_q^{-1}\nabla\cdot(w_q\nabla)$. By \eqref{eq:TC}, the jump of $\partial_{x_N}u$ across $S$ equals $2q\,\overline{\partial_{x_N}u}$, where the bar denotes the average of the two one-sided values at $S$, so that in the sense of distributions
\[
  Au=\Delta u-2q\,\delta_S\,\overline{\partial_{x_N}u}.
\]
This is the meaning of \eqref{eq:L}. The drift points into the half-space of larger weight. In \cite{MM26a,TZ16} the operator is written with the sign $+2q$, which is the sign in the formal adjoint of $A$ with respect to $\dd x$, namely $v\mapsto\Delta v+2q\,\partial_{x_N}(\delta_S\,\overline v)$; the kernel \eqref{eq:Gq} and the transmission condition \eqref{eq:TC} are the same. Lemma~\ref{lem:weighted}(d) is thus the multidimensional form of the classical fact that skew Brownian motion is symmetric with respect to its speed measure \cite{Lej06}. Dirichlet forms $\int\nabla u\cdot\nabla v\,\rho\dd x$ whose density $\rho$ jumps across interfaces are used to construct skew diffusions in \cite{Tru05,Ram11,ORT15}; Atar and Budhiraja \cite{AB15} construct multidimensional skew Brownian motion by a stochastic differential equation with local time.

\begin{remark}\label{rem:noncontraction}
For $q\neq0$ the skew Brownian semigroup is \emph{not} a contraction on $L^1(\RN,\dd x)$. Indeed, by (P3),
\[
\norm{T(t)}_{L^1(\dd x)\to L^1(\dd x)}=\sup_{y}\int_{\RN}G_q(x,y,t)\dd x=1+|q| ,
\]
the supremum being approached as $y_N\to0$ from the side where $-q\sgn(y_N)>0$. By interpolation with $L^\infty$, $\norm{T(t)}_{L^p(\dd x)}\le(1+|q|)^{1/p}$ for $1\le p<\infty$, and for $0<|q|<1$ contraction also fails in $L^2(\dd x)$ (Proposition~\ref{prop:nondiss}). For $|q|<1$ the norms of $L^p(m_q)$ and $L^p(\RN)$ are equivalent, so $T$ has the same generator in both spaces, and the kernel, gradient and exit-law formulas do not depend on the choice of the norm. Symmetry, self-adjointness, contractivity and the spectral calculus used below refer to $L^2(m_q)$, and they do not hold on $L^2(\RN,\dd x)$.
\end{remark}

The next lemma identifies $A$ on two classes of functions.

\begin{lemma}\label{lem:domain}
Let $|q|<1$.
\begin{enumerate}[label=\textup{(\alph*)}]
\item If $u\in C_c^\infty(\RN\setminus S)$, then $u\in\Dom(A)$ and $Au=\Delta u$.
\item Let $N=1$, and let $f\colon\R\to\R$ be continuous, such that $f|_{[0,\infty)}$ and $f|_{(-\infty,0]}$ are of class $C^2$ (with one-sided derivatives at $0$), $f$, $f'$, $f''$ are bounded and square integrable on each half-line, and $(1-q)f'(0^+)=(1+q)f'(0^-)$. Then $f\in\Dom(A)$ and $Af=f''$, where $f''$ is computed on each half-line.
\end{enumerate}
\end{lemma}

\begin{proof}
On each open half-space, $y\mapsto|y_N|$ is affine, so both terms of \eqref{eq:Gq} solve the heat equation in $(y,t)$:
\[
  \partial_tG_q(x,y,t)=\Delta_yG_q(x,y,t),\qquad y\notin S,\ t>0 .
\]
The derivatives of $G_q$ in $(y,t)$ have Gaussian bounds, uniformly for $t$ in compact subsets of $(0,\infty)$, which justifies the differentiations under the integral sign below.

(a) Fix $x\in\RN$. Since the support of $u$ does not meet $S$, we may integrate by parts without boundary terms. Therefore
\[
  \partial_tT(t)u(x)=\int_{\RN}\Delta_yG_q(x,y,t)u(y)\dd y=\int_{\RN}G_q(x,y,t)\Delta u(y)\dd y=T(t)\Delta u(x),\qquad t>0 .
\]
Integrating from $\varepsilon$ to $t$, we get $T(t)u-T(\varepsilon)u=\int_\varepsilon^tT(s)\Delta u\dd s$ for $0<\varepsilon<t$. Letting $\varepsilon\to0$, we obtain by strong continuity
\[
  T(t)u-u=\int_0^tT(s)\Delta u\dd s\qquad\text{in }L^2(m_q).
\]
Hence $u\in\Dom(A)$ and $Au=\Delta u$.

(b) We argue as in (a), but we integrate by parts separately on $(0,\infty)$ and on $(-\infty,0)$. Since the terms at $\pm\infty$ vanish, we obtain
\[
\begin{aligned}
  \partial_tT(t)f(x)={}&T(t)f''(x)+f(0)\bigl[\partial_yG_q(x,0^-,t)-\partial_yG_q(x,0^+,t)\bigr]\\
  &+G_q(x,0^+,t)f'(0^+)-G_q(x,0^-,t)f'(0^-).
\end{aligned}
\]
For $N=1$, \eqref{eq:Gq} reads
\[
  G_q(x,y,t)=g(x-y,t)\mp q\,g(|x|\pm y,t),\qquad\pm y>0 .
\]
Since $g$ is even, it follows that $G_q(x,0^\pm,t)=(1\mp q)g(x,t)$. Both one-sided derivatives $\partial_yG_q(x,0^\pm,t)$ are equal to $-\partial_zg(x,t)-q\,\partial_zg(|x|,t)$, where $\partial_z$ denotes the derivative in the space variable, so the bracket vanishes. By the transmission condition, the last two terms add up to
\[
  g(x,t)\bigl[(1-q)f'(0^+)-(1+q)f'(0^-)\bigr]=0 .
\]
Therefore $\partial_tT(t)f=T(t)f''$, and we conclude as in (a).
\end{proof}

\begin{proposition}\label{prop:nondiss}
Let $0<|q|<1$. Then $\norm{T(t)}_{L^2(\RN,\dd x)\to L^2(\RN,\dd x)}$ depends neither on $t>0$ nor on $N\ge1$, and
\[
  1<\norm{T(t)}_{L^2(\RN,\dd x)\to L^2(\RN,\dd x)}\le(1+|q|)^{1/2}.
\]
\end{proposition}

\begin{proof}
\emph{Step 1: the norm does not depend on $t$.} By \eqref{eq:Gq}, the kernel satisfies the scaling relation
\[
  G_q(\lambda x,\lambda y,\lambda^2t)=\lambda^{-N}G_q(x,y,t),\qquad\lambda>0 .
\]
Let $D_\lambda f(x)=\lambda^{-N/2}f(x/\lambda)$. These dilations are unitary on $L^2(\RN,\dd x)$, and the scaling relation gives $T(\lambda^2t)D_\lambda=D_\lambda T(t)$. Therefore $\norm{T(\lambda^2t)}=\norm{T(t)}$ for all $\lambda,t>0$. The upper bound was proved in Remark~\ref{rem:noncontraction}.

\emph{Step 2: the case $N=1$.} By Step 1, it suffices to find $f$ and $t>0$ with $\norm{T(t)f}_{L^2(\dd x)}>\norm f_{L^2(\dd x)}$. For $f\in\Dom(A)$, the derivative of $\norm{T(t)f}^2_{L^2(\dd x)}$ at $t=0$ equals $2\langle Af,f\rangle_{L^2(\dd x)}$. Hence it suffices to find $f\in\Dom(A)$ with $\langle Af,f\rangle_{L^2(\dd x)}>0$.

Let $0<q<1$ and $r=\frac{1-q}{1+q}$, so that the transmission condition reads $f'(0^-)=rf'(0^+)$. For $f$ as in Lemma~\ref{lem:domain}(b), we integrate by parts on each half-line. Since $r-1=-\frac{2q}{1+q}$, we obtain
\begin{equation}\label{eq:Aff}
  \langle Af,f\rangle_{L^2(\dd x)}=-\int_\R|f'|^2\dd x+f(0)\bigl(f'(0^-)-f'(0^+)\bigr)=-\int_\R|f'|^2\dd x-\frac{2q}{1+q}\,f(0)f'(0^+).
\end{equation}
We now choose $f$. For $\theta,\varepsilon\in(0,1)$, let
\[
  f(x)=(1-\theta)e^{-x}+\theta\,e^{-x/\varepsilon}\quad(x\ge0),\qquad f(x)=(1+b)e^{x}-b\,e^{x/\varepsilon}\quad(x<0),
\]
where $b=\bigl(r\theta+\varepsilon(1+r(1-\theta))\bigr)/(1-\varepsilon)$ is the value for which the transmission condition holds. Then $f(0)=1$ and $f'(0^+)=-(1-\theta)-\theta/\varepsilon$. When $|f'|^2$ is integrated on each half-line, the cross terms stay bounded as $\varepsilon\to0$. Since $b=r\theta+O(\varepsilon)$, \eqref{eq:Aff} gives
\[
  \langle Af,f\rangle_{L^2(\dd x)}=\frac1\varepsilon\Bigl(\frac{2q}{1+q}\,\theta-\frac{1+r^2}{2}\,\theta^2\Bigr)+O(1)\qquad(\varepsilon\to0).
\]
Therefore $\langle Af,f\rangle_{L^2(\dd x)}>0$ for $0<\theta<4q/\bigl((1+q)(1+r^2)\bigr)$ and $\varepsilon$ small enough.
The case $-1<q<0$ follows from the reflection $x\mapsto-x$, which changes $q$ into $-q$.

\emph{Step 3: the case $N\ge2$.} By \eqref{eq:Gq},
\[
  G_q(x,y,t)=g_{N-1}(\tilde x-\tilde y,t)\,G^{(1)}_q(x_N,y_N,t),
\]
where $g_{N-1}$ is the heat kernel of $\R^{N-1}$ and $G^{(1)}_q$ is the kernel for $N=1$. Hence $T(t)=e^{t\Delta}\otimes T^{(1)}(t)$ on $L^2(\RN)=L^2(\R^{N-1})\otimes L^2(\R)$, where $e^{t\Delta}$ is the heat semigroup of $\R^{N-1}$ and $T^{(1)}$ is the skew Brownian semigroup for $N=1$. Since the norm of a tensor product is the product of the norms and $\norm{e^{t\Delta}}=1$, we get $\norm{T(t)}=\norm{T^{(1)}(t)}$, and Step~2 applies.
\end{proof}

\subsection{Bochner subordination}
Let $\beta=(\beta_t)_{t>0}$ be a Bochner subordinator. That is, $\beta$ is a vaguely continuous convolution semigroup of sub-probability measures on $[0,\infty)$ with $\beta_t\to\varepsilon_0$ vaguely as $t\to0$. Its Laplace transform is $\mathcal L(\beta_t)(\lambda)=e^{-tf(\lambda)}$ for a Bernstein function $f$ \cite{SSV12}. For a bounded $C_0$-semigroup $(P_t)$ on a Banach space $X$, the subordinated semigroup is defined by
\[
  P^\beta_t u:=\int_0^\infty P_s u\,\beta_t(\dd s),\qquad t>0,\qquad P^\beta_0=I .
\]
The integral is a Bochner integral in $X$. Following \cite{HM10}, $\beta$ is called a $\mathcal C^1$-subordinator if $t\mapsto\beta_t$ is continuously differentiable from $(0,\infty)$ into the Banach algebra $\mathcal S$ of bounded Borel measures on $[0,\infty)$, normed by total variation, with derivative $\beta'_t\in\mathcal S$.

\subsection{The stable subordinator}
The one-sided stable subordinator of index $\alpha\in(0,1)$ is denoted by $\eta^\alpha=(\eta^\alpha_t)_{t>0}$. Its Laplace transform is
\[
  \mathcal L(\eta^\alpha_t)(\lambda)=e^{-t\lambda^\alpha},\qquad\lambda>0 .
\]
Its L\'evy measure is $\nu_\alpha(\dd s)=\frac{\alpha}{\Gamma(1-\alpha)}s^{-1-\alpha}\dd s$ \cite[Example~1.3.18]{App09}. For each $t>0$, $\eta^\alpha_t(\dd s)=\rho^\alpha_t(s)\dd s$ with a smooth density, and we set
\[
  \dot\rho^\alpha_t(s):=\partial_t\rho^\alpha_t(s),\qquad s,t>0 .
\]

\begin{lemma}\label{lem:stable}
Let $\alpha\in(0,1)$. Then:
\begin{enumerate}[label=\textup{(\alph*)}]
\item $\rho^\alpha_t(s)=t^{-1/\alpha}\rho^\alpha_1(st^{-1/\alpha})$ for $s,t>0$.
\item $\rho^\alpha_1(s)\sim\frac{\alpha}{\Gamma(1-\alpha)}s^{-1-\alpha}$ and $(\rho^\alpha_1)'(s)=O(s^{-2-\alpha})$ as $s\to\infty$. As $s\downarrow0$, $\rho^\alpha_1$ and all its derivatives decay faster than any power of $s$.
\item For $s,t>0$,
\begin{equation}\label{eq:qformula}
  \dot\rho^\alpha_t(s)=-\frac1{\alpha t}\,\partial_s\bigl(s\rho^\alpha_t(s)\bigr).
\end{equation}
\item $\int_0^\infty \dot\rho^\alpha_t(s)\dd s=0$ and $\norm{\dot\rho^\alpha_t}_{L^1(0,\infty)}=c_\alpha/t$, where
\[
c_\alpha:=\frac1\alpha\int_0^\infty\bigl|\partial_s\bigl(s\rho^\alpha_1(s)\bigr)\bigr|\dd s<\infty .
\] The map $t\mapsto\eta^\alpha_t$ is continuously differentiable in total variation, with $(\eta^\alpha_t)'=\dot\rho^\alpha_t(s)\dd s$.
\end{enumerate}
\end{lemma}

\begin{proof}
\emph{(a)--(b)} Both sides of (a) have the Laplace transform $e^{-t\lambda^\alpha}$. The behavior at infinity in (b) follows from the series expansion of $\rho^\alpha_1$ in \cite[Section~2.4]{Zol86}, which may be differentiated term by term, and the rapid decay of $\rho^\alpha_1$ and its derivatives at $0$ follows from Kanter's representation \cite{Kan75}.

\emph{(c)} We differentiate (a) in $t$. With $u=st^{-1/\alpha}$, we get
\[
  \partial_t\rho^\alpha_t(s)=-\frac1{\alpha t}\,t^{-1/\alpha}\rho^\alpha_1(u)-\frac{s}{\alpha t}\,t^{-2/\alpha}(\rho^\alpha_1)'(u)=-\frac1{\alpha t}\bigl(\rho^\alpha_t(s)+s\,\partial_s\rho^\alpha_t(s)\bigr),
\]
which is \eqref{eq:qformula}.

\emph{(d)} By (b), $s\rho^\alpha_t(s)\to0$ as $s\to0$ and as $s\to\infty$. Therefore, by \eqref{eq:qformula},
\[
  \int_0^\infty\dot\rho^\alpha_t(s)\dd s=-\frac1{\alpha t}\Bigl[s\rho^\alpha_t(s)\Bigr]_{s=0}^{s=\infty}=0 .
\]
By scaling, $\int_0^\infty|\partial_s(s\rho^\alpha_t(s))|\dd s$ does not depend on $t$. This integral is finite, since $\rho^\alpha_1\in L^1$ and $s(\rho^\alpha_1)'(s)$ is integrable: it is $O(s^{-1-\alpha})$ at infinity by (b), and it decays rapidly at $0$. This gives $\norm{\dot\rho^\alpha_t}_{L^1}=c_\alpha/t$.

The differentiability in total variation is known \cite{CK91}, \cite[Section~2.2]{HM10}; we include the short proof. By (a) and (c),
\[
  \dot\rho^\alpha_\tau(s)=\tau^{-1-1/\alpha}\,\dot\rho^\alpha_1\bigl(s\tau^{-1/\alpha}\bigr),\qquad s,\tau>0 .
\]
Since dilations are continuous in $L^1$, the map $\tau\mapsto\dot\rho^\alpha_\tau$ is continuous in $L^1$. Since
\[
  \frac{\rho^\alpha_{t+h}-\rho^\alpha_t}{h}-\dot\rho^\alpha_t=\frac1h\int_t^{t+h}\bigl(\dot\rho^\alpha_\tau-\dot\rho^\alpha_t\bigr)\dd\tau ,
\]
it follows that
\[
  \Bigl\|\frac{\rho^\alpha_{t+h}-\rho^\alpha_t}{h}-\dot\rho^\alpha_t\Bigr\|_{L^1}\le\sup_{|\tau-t|\le|h|}\norm{\dot\rho^\alpha_\tau-\dot\rho^\alpha_t}_{L^1}\longrightarrow0\qquad(h\to0).
\]
\end{proof}

For $\alpha=\frac12$ we have the closed forms
\begin{equation}\label{eq:half}
  \rho^{1/2}_t(s)=\frac{t}{2\sqrt\pi}\,s^{-3/2}e^{-t^2/(4s)},\qquad
  \dot\rho^{1/2}_t(s)=\frac{1}{2\sqrt\pi}\,s^{-3/2}e^{-t^2/(4s)}\Bigl(1-\frac{t^2}{2s}\Bigr).
\end{equation} The first one is the L\'evy distribution \cite[Example~1.3.19]{App09}. By Lemma~\ref{lem:stable}(d), $\dot\rho^\alpha_t$ changes sign, so the exit-law kernel of Section~\ref{sec:exit} can take negative values (Remark~\ref{rem:signed}).

\subsection{Exit laws and potentials}
Let $P=(P_t)_{t\ge0}$ be a strongly continuous sub-Markovian contraction semigroup on $L^2(m)$, with generator $A_P$. We recall the definitions of \cite{HM10}.
\begin{itemize}[leftmargin=1.6em]
\item A nonnegative measurable function $u$ is \emph{$P$-excessive} if $P_tu\le u$ for all $t>0$ and $P_tu\to u$ $m$-a.e. as $t\to0$. It is a \emph{$P$-pseudo-potential} if, in addition, $P_tu\in L^2(m)$ for all $t>0$. It is a \emph{$P$-potential} if, moreover, $P_tu\in\Dom(A_P)$ for all $t>0$.
\item A \emph{$P$-exit law} is a family $\varphi=(\varphi_t)_{t>0}\subset L^2_+(m)$ satisfying the exit equation
\[
  P_s\varphi_t=\varphi_{s+t},\qquad s,t>0 .
\]
\end{itemize}
The basic link is \cite[Proposition~1.1]{HM10}: if $\varphi$ is a $P$-exit law such that $\int_t^\infty\varphi_s\dd s\in L^2(m)$ for all $t>0$, then $u=\int_0^\infty\varphi_s\dd s$ is a $P$-potential and $\varphi_t=-A_PP_tu$. Moreover, if $\beta$ is a $\mathcal C^1$-subordinator, then by \cite[Theorem~2.3]{HM10} every $P^\beta$-pseudo-potential $h$ with $P^\beta_th\to0$ in $L^2(m)$ as $t\to\infty$ is the integral $h=\int_0^\infty\psi_s\dd s$ of a unique $P^\beta$-exit law $\psi$ with $\int_t^\infty\psi_s\dd s\in L^2(m)$ for all $t>0$, and $\psi_t=-\int_0^\infty P_sh\,\beta'_t(\dd s)$ if $h\in L^2_+(m)$. The condition $P^\beta_th\to0$, which is not stated explicitly in \cite{HM10}, is necessary, because $P^\beta_th=\int_t^\infty\psi_s\dd s$; it fails, for example, for $h=1$ when $m$ is finite and $P^\beta_t1=1$. For $P=T$ with $|q|<1$ and $\beta=\eta^\alpha$ it always holds, by Lemma~\ref{lem:decay}.

\section{The subordinated skew Brownian semigroup}\label{sec:sub}
Let $\alpha\in(0,1)$. We define the subordinated skew Brownian semigroup by $T^\alpha(0)=I$ and
\begin{equation}\label{eq:Talpha}
  T^\alpha(t)f:=\int_0^\infty T(s)f\,\rho^\alpha_t(s)\dd s,\qquad t>0 .
\end{equation}
Here $f$ belongs to $L^p(m_q)$, $1\le p<\infty$, or to $C_0(\RN)$. The integral converges as a Bochner integral, because $\sup_s\norm{T(s)}<\infty$ and $\rho^\alpha_t$ is a probability density. For $f\in L^\infty(\RN)$, where $T$ is not strongly continuous, \eqref{eq:Talpha} is understood pointwise, with $T(s)f(x)=\int_{\RN}G_q(x,y,s)f(y)\dd y$; the integrand is measurable in $(s,x)$ and bounded by $\norm f_\infty$. We also introduce the fractional heat kernel
\begin{equation}\label{eq:galpha}
  g^\alpha(z,t):=\int_0^\infty g(z,s)\rho^\alpha_t(s)\dd s,\qquad z\in\RN,\ t>0,
\end{equation}
which is the kernel of $e^{-t(-\Delta)^\alpha}$ \cite[Example~1.3.28]{App09}. It is radial, decreasing in $|z|$, has unit mass, and satisfies $g^\alpha(z,t)=t^{-N/(2\alpha)}g^\alpha(zt^{-1/(2\alpha)},1)$. There are constants $0<\kappa_1\le\kappa_2$, depending only on $N$ and $\alpha$, such that \cite{BG60}
\begin{equation}\label{eq:BG}
  \kappa_1\min\Bigl(t^{-\frac N{2\alpha}},\frac{t}{|z|^{N+2\alpha}}\Bigr)\le g^\alpha(z,t)\le\kappa_2\min\Bigl(t^{-\frac N{2\alpha}},\frac{t}{|z|^{N+2\alpha}}\Bigr).
\end{equation}

\subsection{Basic properties}
\begin{proposition}\label{prop:basic}
Let $|q|\le1$ and $\alpha\in(0,1)$. Then:
\begin{enumerate}[label=\textup{(\arabic*)}]
\item $T^\alpha(t+s)=T^\alpha(t)T^\alpha(s)$ for all $t,s\ge0$.
\item $\norm{T^\alpha(t)f}_{L^p(m_q)}\le\norm f_{L^p(m_q)}$ for all $t\ge0$, $1\le p\le\infty$ and $f\in L^p(m_q)$.
\item If $f\ge0$, then $T^\alpha(t)f\ge0$.
\item $T^\alpha(t)1=1$.
\item $\lim_{t\downarrow0}\norm{T^\alpha(t)f-f}_{L^p(m_q)}=0$ for all $f\in L^p(m_q)$, $1\le p<\infty$, $|q|<1$.
\end{enumerate}
\end{proposition}

\begin{proof}
Properties (1)--(4) are standard \cite[Chapter~13]{SSV12}: they follow from $\rho^\alpha_t*\rho^\alpha_s=\rho^\alpha_{t+s}$, Lemma~\ref{lem:weighted}(c) and the positivity and conservativeness of $T(s)$. For (5), we write
\[
  T^\alpha(t)f-f=\int_0^\infty\bigl(T(s)f-f\bigr)\rho^\alpha_t(s)\dd s
\]
and split the integral at a small $\delta>0$. The first part is small by the strong continuity of $T$ on $L^p(m_q)$, which follows from that on $L^p(\RN)$ shown after (P4), and the second is at most $2\norm f\int_{\delta t^{-1/\alpha}}^\infty\rho^\alpha_1(u)\dd u$, which tends to $0$ as $t\to0$.
\end{proof}

\subsection{Kernel representation}
\begin{theorem}\label{thm:kernel}
Let $|q|\le1$ and $\alpha\in(0,1)$. For $f\in L^p(m_q)$, $1\le p\le\infty$, or $f\in C_0(\RN)$,
\[
  T^\alpha(t)f(x)=\int_{\RN}G^\alpha_q(x,y,t)f(y)\dd y,\qquad G^\alpha_q(x,y,t):=\int_0^\infty G_q(x,y,s)\rho^\alpha_t(s)\dd s .
\]
The kernel has the explicit form
\begin{equation}\label{eq:Galpha}
  G^\alpha_q(x,y,t)=g^\alpha(x-y,t)-q\sgn(y_N)\,g^\alpha\bigl(R(x,y),t\bigr),
\end{equation}
and the following properties hold for all $t,s>0$ and $x,y\notin S$:
\begin{enumerate}[label=\textup{(\roman*)}]
\item $(1-|q|)\,g^\alpha(x-y,t)\le G^\alpha_q(x,y,t)\le(1+|q|)\,g^\alpha(x-y,t)$. Consequently, with the constants of \eqref{eq:BG},
\[
  \kappa_1(1-|q|)\min\Bigl(t^{-\frac N{2\alpha}},\tfrac{t}{|x-y|^{N+2\alpha}}\Bigr)\le G^\alpha_q(x,y,t)\le\kappa_2(1+|q|)\min\Bigl(t^{-\frac N{2\alpha}},\tfrac{t}{|x-y|^{N+2\alpha}}\Bigr).
\]
\item $\int_{\RN}G^\alpha_q(x,y,t)\dd y=1$.
\item $\displaystyle\int_{\RN}G^\alpha_q(x,y,t)\dd x=1-q\sgn(y_N)\,\Phi^\alpha_t(|y_N|)$, where
\[
  \Phi^\alpha_t(a):=\int_0^\infty\erfc\Bigl(\frac{a}{2\sqrt s}\Bigr)\rho^\alpha_t(s)\dd s=2\int_a^\infty g^\alpha_1(r,t)\dd r\in(0,1],
\]
and $g^\alpha_1$ denotes the one-dimensional fractional heat kernel.
\item $w_q(x)\,G^\alpha_q(x,y,t)=w_q(y)\,G^\alpha_q(y,x,t)$ and $\displaystyle\int_{\RN}w_q(x)G^\alpha_q(x,y,t)\dd x=w_q(y)$.
\item $\int_{\RN}G^\alpha_q(x,z,t)G^\alpha_q(z,y,s)\dd z=G^\alpha_q(x,y,t+s)$.
\item $x\mapsto G^\alpha_q(x,y,t)$ is continuous on $\RN$. The map $t\mapsto G^\alpha_q(x,y,t)$ is $C^1$ on $(0,\infty)$ for $x\neq y$, with
\begin{equation}\label{eq:dtG}
  \partial_tG^\alpha_q(x,y,t)=\int_0^\infty G_q(x,y,s)\,\dot\rho^\alpha_t(s)\dd s .
\end{equation}
\item For $1\le p\le r\le\infty$ and $f\in L^p(\RN)$,
\[
  \norm{T^\alpha(t)f}_{L^r}\le(1+|q|)\,\norm{g^\alpha(\cdot,1)}_{L^\gamma}\,t^{-\frac N{2\alpha}\left(\frac1p-\frac1r\right)}\norm f_{L^p},
\]
where $1+\frac1r=\frac1\gamma+\frac1p$.
\end{enumerate}
\end{theorem}

\begin{proof}
\emph{Kernel representation.} By (P1), $|G_q(x,y,s)|\le(1+|q|)g(x-y,s)$, and by \eqref{eq:galpha},
\[
  \int_0^\infty\!\!\int_{\RN} g(x-y,s)|f(y)|\dd y\,\rho^\alpha_t(s)\dd s=\bigl(g^\alpha(\cdot,t)*|f|\bigr)(x)<\infty\qquad\text{for a.e. }x .
\]
So Fubini's theorem applies and gives the kernel representation. Inserting \eqref{eq:Gq} into the definition of $G^\alpha_q$ and using \eqref{eq:galpha} for both terms, we obtain \eqref{eq:Galpha}.

(i)--(iv) We integrate (P1)--(P3) and Lemma~\ref{lem:weighted}(a)--(b) against $\rho^\alpha_t(s)\dd s$ and use Tonelli's theorem; the second pair of inequalities in (i) then follows from \eqref{eq:BG}. For the second expression of $\Phi^\alpha_t$, we integrate first in $\tilde x$. Since the marginal of $g^\alpha(\cdot,t)$ on the last coordinate is $g^\alpha_1(\cdot,t)$, we get
\[
  \int_{\RN}g^\alpha\bigl(R(x,y),t\bigr)\dd x=\int_\R g^\alpha_1\bigl(|x_N|+|y_N|,t\bigr)\dd x_N=2\int_{|y_N|}^\infty g^\alpha_1(r,t)\dd r .
\]

(v) By Tonelli's theorem, (P4) and the identity $\rho^\alpha_t*\rho^\alpha_s=\rho^\alpha_{t+s}$, we have
\[
  \int_{\RN}G^\alpha_q(x,z,t)G^\alpha_q(z,y,s)\dd z=\int_0^\infty\!\!\int_0^\infty G_q(x,y,u+v)\,\rho^\alpha_t(u)\rho^\alpha_s(v)\dd u\dd v=G^\alpha_q(x,y,t+s).
\]

(vi) Continuity in $x$ follows from \eqref{eq:Galpha}, since $g^\alpha(\cdot,t)$ and $x\mapsto R(x,y)$ are continuous. Now let $x\neq y$. By (P1), $0\le G_q(x,y,s)\le(1+|q|)g(x-y,s)$, and the right-hand side is bounded in $s>0$, say by $M$. For $h\neq0$, it follows that
\[
  \Bigl|\frac{G^\alpha_q(x,y,t+h)-G^\alpha_q(x,y,t)}{h}-\int_0^\infty G_q(x,y,s)\,\dot\rho^\alpha_t(s)\dd s\Bigr|\le M\,\Bigl\|\frac{\rho^\alpha_{t+h}-\rho^\alpha_t}{h}-\dot\rho^\alpha_t\Bigr\|_{L^1},
\]
which tends to $0$ as $h\to0$ by Lemma~\ref{lem:stable}(d). This proves \eqref{eq:dtG}. The right-hand side of \eqref{eq:dtG} is continuous in $t$, since $t\mapsto\dot\rho^\alpha_t$ is continuous in $L^1$.

(vii) By (i), $|T^\alpha(t)f|\le(1+|q|)\,g^\alpha(\cdot,t)*|f|$. Hence Young's inequality gives
\[
  \norm{T^\alpha(t)f}_{L^r}\le(1+|q|)\norm{g^\alpha(\cdot,t)}_{L^\gamma}\norm f_{L^p},\qquad1+\frac1r=\frac1\gamma+\frac1p .
\]
By scaling, $\norm{g^\alpha(\cdot,t)}_{L^\gamma}=t^{-\frac N{2\alpha}\left(1-\frac1\gamma\right)}\norm{g^\alpha(\cdot,1)}_{L^\gamma}$, and $1-\frac1\gamma=\frac1p-\frac1r$.
\end{proof}

\subsection{The kernel at the interface}
We first collect the bounds that we need here and in Section~\ref{sec:exit}.

\begin{lemma}\label{lem:grad}
Let $\alpha\in(0,1)$. For every $t>0$, the function $g^\alpha(\cdot,t)$ is of class $C^\infty$ on $\RN$, and $\partial_{z_N}g^\alpha(z,t)<0$ whenever $z_N>0$. There are constants $C_\nabla$ and $C_0$, depending only on $N$ and $\alpha$, such that for all $z\in\RN$ and $t>0$:
\begin{enumerate}[label=\textup{(\alph*)}]
\item $\displaystyle|\nabla_zg^\alpha(z,t)|\le C_\nabla\,t^{-\frac1{2\alpha}}\min\Bigl(t^{-\frac N{2\alpha}},\frac{t}{|z|^{N+2\alpha}}\Bigr)$;
\item $|\partial_tg^\alpha(z,t)|\le C_0\,t^{-1}g^\alpha(z,t)$.
\end{enumerate}
If $|q|<1$, set $C_1:=C_0\frac{1+|q|}{1-|q|}$ and $C_2:=\frac{4\kappa_2(1+|q|)}{\kappa_1(1-|q|)}$. Then, for all $x,y\notin S$ and $t>0$:
\begin{enumerate}[label=\textup{(\alph*)},resume]
\item $|\partial_tG^\alpha_q(x,y,t)|\le C_1\,t^{-1}G^\alpha_q(x,y,t)$;
\item $G^\alpha_q(x,y,s)\le C_2\,G^\alpha_q(x,y,t)$ for $t\le s\le4t$.
\end{enumerate}
\end{lemma}

\begin{proof}
Since the Fourier transform $e^{-t|\xi|^{2\alpha}}$ of $g^\alpha(\cdot,t)$ decays faster than any power of $|\xi|$, $g^\alpha(\cdot,t)$ is smooth. For $z\in\RN$ and $s>0$, let $u=|z|^2/(4s)$. Then
\[
  |\nabla_zg(z,s)|=\frac{|z|}{2s}\,g(z,s)=s^{-\frac12}u^{\frac12}e^{-u}(4\pi s)^{-\frac N2},\qquad|z\cdot\nabla_zg(z,s)|=2u\,e^{-u}(4\pi s)^{-\frac N2}.
\]
Since $u^{1/2}e^{-u/2}\le1$, $2ue^{-u/2}\le4$ and $(4\pi s)^{-N/2}e^{-u/2}=2^{N/2}g(z,2s)$, we obtain
\begin{equation}\label{eq:gradg}
  |\nabla_zg(z,s)|\le2^{\frac N2}s^{-\frac12}g(z,2s),\qquad|z\cdot\nabla_zg(z,s)|\le2^{\frac N2+2}g(z,2s).
\end{equation}
In particular, $|\nabla_zg(z,s)|\le C\,s^{-(N+1)/2}$, which is integrable against $\rho^\alpha_t(s)\dd s$ by Lemma~\ref{lem:stable}(b). Hence $\nabla_zg^\alpha(z,t)=\int_0^\infty\nabla_zg(z,s)\rho^\alpha_t(s)\dd s$, and $\partial_{z_N}g^\alpha(z,t)=-\int_0^\infty\frac{z_N}{2s}\,g(z,s)\rho^\alpha_t(s)\dd s<0$ for $z_N>0$. By Lemma~\ref{lem:stable}(a), $\rho^\alpha_t(\sigma/2)=2\rho^\alpha_{2^\alpha t}(\sigma)$, and therefore
\begin{equation}\label{eq:g2s}
  \int_0^\infty g(z,2s)\,\rho^\alpha_t(s)\dd s=g^\alpha(z,2^\alpha t).
\end{equation}

(a) By Lemma~\ref{lem:stable}(a) and the scaling of $g$, $\int_0^\infty s^{-1/2}g(z,2s)\rho^\alpha_t(s)\dd s=t^{-\frac1{2\alpha}-\frac N{2\alpha}}\,\Theta(zt^{-\frac1{2\alpha}})$, where $\Theta(\zeta):=\int_0^\infty\sigma^{-1/2}g(\zeta,2\sigma)\rho^\alpha_1(\sigma)\dd\sigma$. On $\{\sigma\ge1\}$ we have $\sigma^{-1/2}\le1$, so by \eqref{eq:g2s} and \eqref{eq:BG} this part of $\Theta(\zeta)$ is at most $g^\alpha(\zeta,2^\alpha)\le2^\alpha\kappa_2\min(1,|\zeta|^{-N-2\alpha})$. On $\{\sigma<1\}$ we have $g(\zeta,2\sigma)\le(8\pi\sigma)^{-N/2}e^{-|\zeta|^2/8}$, so this part is at most $c_0e^{-|\zeta|^2/8}$, with $c_0:=\int_0^1\sigma^{-1/2}(8\pi\sigma)^{-N/2}\rho^\alpha_1(\sigma)\dd\sigma<\infty$ by Lemma~\ref{lem:stable}(b). Hence $\Theta(\zeta)\le C\min(1,|\zeta|^{-N-2\alpha})$, and (a) follows from \eqref{eq:gradg}, since $t^{-N/(2\alpha)}\min\bigl(1,|zt^{-1/(2\alpha)}|^{-N-2\alpha}\bigr)=\min\bigl(t^{-N/(2\alpha)},t|z|^{-N-2\alpha}\bigr)$.

(b) Differentiating the scaling relation $g^\alpha(z,t)=t^{-N/(2\alpha)}g^\alpha(zt^{-1/(2\alpha)},1)$ in $t$ gives
\[
  \partial_tg^\alpha(z,t)=-\frac1{2\alpha t}\bigl(N\,g^\alpha(z,t)+z\cdot\nabla_zg^\alpha(z,t)\bigr).
\]
By \eqref{eq:gradg} and \eqref{eq:g2s}, $|z\cdot\nabla_zg^\alpha(z,t)|\le2^{N/2+2}g^\alpha(z,2^\alpha t)$. By \eqref{eq:BG}, $g^\alpha(z,2^\alpha t)\le2^\alpha(\kappa_2/\kappa_1)\,g^\alpha(z,t)$. This gives (b) with $C_0:=(2\alpha)^{-1}\bigl(N+2^{N/2+2+\alpha}\kappa_2/\kappa_1\bigr)$.

(c) By \eqref{eq:Galpha}, $\partial_tG^\alpha_q(x,y,t)=\partial_tg^\alpha(x-y,t)-q\sgn(y_N)\,\partial_tg^\alpha(R(x,y),t)$. By (b), and since $g^\alpha(\cdot,t)$ is radially decreasing and $|R(x,y)|\ge|x-y|$, we get $|\partial_tG^\alpha_q(x,y,t)|\le C_0(1+|q|)\,t^{-1}g^\alpha(x-y,t)$. Theorem~\ref{thm:kernel}(i) gives (c).

(d) For $t\le s\le4t$, $\min(s^{-N/(2\alpha)},s|z|^{-N-2\alpha})\le4\min(t^{-N/(2\alpha)},t|z|^{-N-2\alpha})$, and (d) follows from Theorem~\ref{thm:kernel}(i).
\end{proof}

\begin{proposition}\label{prop:interface}
Let $|q|\le1$, $\alpha\in(0,1)$, $t>0$ and $y\notin S$, and write $H_\pm=\{x\in\RN:\pm x_N>0\}$.
\begin{enumerate}[label=\textup{(\alph*)}]
\item The restrictions of $G^\alpha_q(\cdot,y,t)$ to $\overline{H_+}$ and to $\overline{H_-}$ are of class $C^\infty$. For $x\notin S$,
\[
  |\nabla_xG^\alpha_q(x,y,t)|\le(1+|q|)\,C_\nabla\,t^{-\frac1{2\alpha}}\min\Bigl(t^{-\frac N{2\alpha}},\frac{t}{|x-y|^{N+2\alpha}}\Bigr).
\]
In particular, $G^\alpha_q(\cdot,y,t)$ is Lipschitz on $\RN$.
\item For every $\tilde x\in\R^{N-1}$, the one-sided normal derivatives at $(\tilde x,0)$ satisfy the transmission condition
\[
  (1-q)\,\partial_{x_N}G^\alpha_q\bigl((\tilde x,0^+),y,t\bigr)=(1+q)\,\partial_{x_N}G^\alpha_q\bigl((\tilde x,0^-),y,t\bigr),
\]
and their difference (value at $0^+$ minus value at $0^-$) equals $2q\sgn(y_N)\,\bigl|\partial_{z_N}g^\alpha\bigl((\tilde x-\tilde y,|y_N|),t\bigr)\bigr|$. If $q\neq0$, this difference does not vanish, so $G^\alpha_q(\cdot,y,t)$ is not of class $C^1$ in any neighborhood of a point of $S$.
\item Let $1\le p\le\infty$, $f\in L^p(\RN)$, and let $T^\alpha(t)f$ be given by the kernel of Theorem~\ref{thm:kernel}. Then $T^\alpha(t)f$ is Lipschitz, its restrictions to $\overline{H_\pm}$ are of class $C^1$, its one-sided normal derivatives satisfy \eqref{eq:TC} at every point of $S$, and
\[
  \norm{\nabla T^\alpha(t)f}_{L^\infty}\le\frac{(1+|q|)\,C_\nabla}{\kappa_1}\,\norm{g^\alpha(\cdot,1)}_{L^{p'}}\,t^{-\frac1{2\alpha}-\frac N{2\alpha p}}\,\norm f_{L^p},\qquad\frac1p+\frac1{p'}=1 .
\]
\end{enumerate}
\end{proposition}

\begin{proof}
(a) On $\overline{H_+}$, $G^\alpha_q(x,y,t)=g^\alpha(x-y,t)-q\sgn(y_N)\,g^\alpha\bigl((\tilde x-\tilde y,x_N+|y_N|),t\bigr)$, which is the restriction of a $C^\infty$ function on $\RN$ by Lemma~\ref{lem:grad}; the same holds on $\overline{H_-}$, with $-x_N$ in place of $x_N$. For $x\in H_\pm$, the gradient of $x\mapsto g^\alpha(R(x,y),t)$ is $\bigl(\nabla_{\tilde z}g^\alpha,\pm\partial_{z_N}g^\alpha\bigr)(R(x,y),t)$, whose length is $|\nabla_zg^\alpha(R(x,y),t)|$. The bound in Lemma~\ref{lem:grad}(a) is a decreasing function of $|z|$, and $|R(x,y)|\ge|x-y|$, so both terms of $G^\alpha_q$ satisfy that bound at $z=x-y$. A continuous function that is $C^1$ on each closed half-space, with a bounded gradient, is Lipschitz.

(b) Let $a:=\partial_{z_N}g^\alpha\bigl((\tilde x-\tilde y,|y_N|),t\bigr)$; then $a<0$ by Lemma~\ref{lem:grad}. Since $\partial_{z_N}g^\alpha$ is odd in $z_N$, the derivative of $x\mapsto g^\alpha(x-y,t)$ in $x_N$ at $x_N=0$ is $-\sgn(y_N)\,a$, and the derivatives of $x\mapsto g^\alpha(R(x,y),t)$ at $x_N=0^\pm$ are $\pm a$. Hence
\[
  \partial_{x_N}G^\alpha_q\bigl((\tilde x,0^\pm),y,t\bigr)=-\sgn(y_N)\,a\,(1\pm q),
\]
which gives the transmission condition and the value $-2q\sgn(y_N)\,a=2q\sgn(y_N)|a|$ of the difference.

(c) By (a) and \eqref{eq:BG}, $|\nabla_xG^\alpha_q(x,y,t)|\le(1+|q|)(C_\nabla/\kappa_1)\,t^{-1/(2\alpha)}g^\alpha(x-y,t)$ for $x\notin S$, and this bound remains valid for the one-sided gradients at $S$. Fix $x_0\in\overline{H_+}$. For $x\in\overline{H_+}$ with $|x-x_0|\le1$, the one-sided gradients are dominated by $k(y):=C\sup_{|x'-x_0|\le1}g^\alpha(x'-y,t)$, which belongs to $L^{p'}$ because $g^\alpha(\cdot,t)$ is radial, decreasing and integrable. By dominated convergence, $T^\alpha(t)f$ is $C^1$ on $\overline{H_+}$, with gradient $\int_{\RN}\nabla_xG^\alpha_q(x,y,t)f(y)\dd y$; the same holds on $\overline{H_-}$. The transmission condition follows from (b) by linearity. Finally, Hölder's inequality and the scaling $\norm{g^\alpha(\cdot,t)}_{L^{p'}}=t^{-N/(2\alpha p)}\norm{g^\alpha(\cdot,1)}_{L^{p'}}$ give the bound.
\end{proof}

On $L^2(m_q)$, Proposition~\ref{prop:interface}(c) agrees with Theorem~\ref{thm:generator}(b) below, which gives $T^\alpha(t)L^2(m_q)\subset\bigcap_{k\ge1}\Dom(\Aa^k)\subset\Dom(A)$.

\subsection{Generator and regularity}
Let $\Aa$ denote the generator of $T^\alpha$, not to be confused with the fractional power $(-A)^\alpha$. Unless stated otherwise, we work on $L^2(m_q)$ with $|q|<1$.

\begin{theorem}\label{thm:generator}
Let $\alpha\in(0,1)$.
\begin{enumerate}[label=\textup{(\alph*)}]
\item Let $(P_t)$ be a $C_0$-semigroup on a Banach space $X$ with $M:=\sup_{t\ge0}\norm{P_t}<\infty$. Let $P^\alpha$ be its subordinate by $\eta^\alpha$, with generator $\mathcal A_{P,\alpha}$. Then $P^\alpha_t X\subset\Dom(\mathcal A_{P,\alpha})$ for all $t>0$, and
\begin{equation}\label{eq:regularity}
  \mathcal A_{P,\alpha}P^\alpha_tu=\frac{\dd}{\dd t}P^\alpha_tu=\int_0^\infty P_su\,\dot\rho^\alpha_t(s)\dd s,\qquad
  \norm{\mathcal A_{P,\alpha}P^\alpha_t}\le\frac{Mc_\alpha}{t}.
\end{equation}
In particular, this holds for $T$ on $L^p(\RN)$, $1\le p<\infty$, on $L^p(m_q)$, and on $C_0(\RN)$.
\item On $L^2(m_q)$ we have $T^\alpha(t)=e^{-t(-A)^\alpha}$, defined by the spectral theorem, and $\Aa=-(-A)^\alpha$. Moreover,
\[
  T^\alpha(t)L^2(m_q)\subset\bigcap_{k\ge1}\Dom\bigl(\Aa^k\bigr),\qquad\norm{\Aa T^\alpha(t)}_{L^2(m_q)}\le\frac1{e\,t}.
\]
\end{enumerate}
\end{theorem}

\begin{proof}
(a) Let $u\in X$ and $t>0$. For $0<|h|<t/2$, we have
\[
  \frac{P^\alpha_{t+h}u-P^\alpha_tu}{h}-\int_0^\infty P_su\,\dot\rho^\alpha_t(s)\dd s=\int_0^\infty P_su\Bigl(\frac{\rho^\alpha_{t+h}(s)-\rho^\alpha_t(s)}{h}-\dot\rho^\alpha_t(s)\Bigr)\dd s .
\]
Since $\norm{P_s}\le M$, the norm of the right-hand side is at most
\[
  M\norm u\,\Bigl\|\frac{\rho^\alpha_{t+h}-\rho^\alpha_t}{h}-\dot\rho^\alpha_t\Bigr\|_{L^1},
\]
which tends to $0$ as $h\to0$, because $t\mapsto\eta^\alpha_t$ is $\mathcal C^1$ in total variation (Lemma~\ref{lem:stable}(d)). Hence $t\mapsto P^\alpha_tu$ is differentiable, with derivative $\int_0^\infty P_su\,\dot\rho^\alpha_t(s)\dd s$. For $h>0$ we also have
\[
  \frac{P^\alpha_h-I}{h}\,P^\alpha_tu=\frac{P^\alpha_{t+h}u-P^\alpha_tu}{h}.
\]
Letting $h\downarrow0$, we infer that $P^\alpha_tu\in\Dom(\mathcal A_{P,\alpha})$ and that \eqref{eq:regularity} holds. The norm bound follows from $\norm{\dot\rho^\alpha_t}_{L^1}=c_\alpha/t$.

(b) By Lemma~\ref{lem:weighted}(d), $A$ is self-adjoint and nonpositive on $L^2(m_q)$. Let $E$ be the spectral resolution of $-A$, so that $T(s)=\int_{[0,\infty)}e^{-s\lambda}\dd E(\lambda)$. By Fubini's theorem and the Laplace transform of $\eta^\alpha_t$, we obtain
\[
  T^\alpha(t)=\int_{[0,\infty)}\Bigl(\int_0^\infty e^{-s\lambda}\rho^\alpha_t(s)\dd s\Bigr)\dd E(\lambda)=\int_{[0,\infty)}e^{-t\lambda^\alpha}\dd E(\lambda)=e^{-t(-A)^\alpha}.
\]
Hence $\Aa=-(-A)^\alpha$, which is Phillips' theorem \cite{Phi52}, \cite[Theorem~13.6]{SSV12}. Finally,
\[
  \sup_{\lambda\ge0}\lambda^{\alpha k}e^{-t\lambda^\alpha}=\Bigl(\frac k{et}\Bigr)^k .
\] Therefore $T^\alpha(t)L^2(m_q)\subset\Dom(\Aa^k)$ for every $k\ge1$, and the case $k=1$ gives the bound $1/(et)$.
\end{proof}

\begin{remark}\label{rem:HMreg}
Theorem~\ref{thm:generator}(a) recovers \cite[Proposition~2.2]{HM10} for $\beta=\eta^\alpha$. Its proof uses only the $\mathcal C^1$ property and the uniform boundedness of $T$, so it also applies in the unweighted spaces $L^p(\RN)$.
\end{remark}

\section{Exit-law representation of pseudo-potentials}\label{sec:exit}
We first compute the Green kernel of $T^\alpha$, which provides explicit potentials.

\begin{proposition}\label{prop:green}
Let $|q|\le1$, $\alpha\in(0,1)$, and $x,y\in\RN$ with $x\ne y$.
\begin{enumerate}[label=\textup{(\alph*)}]
\item If $N>2\alpha$, then
\begin{equation}\label{eq:green}
  U^\alpha_q(x,y):=\int_0^\infty G^\alpha_q(x,y,t)\dd t=c_{N,\alpha}\Bigl[\frac1{|x-y|^{N-2\alpha}}-\frac{q\sgn(y_N)}{|R(x,y)|^{N-2\alpha}}\Bigr],
\end{equation}
where
\[
  c_{N,\alpha}:=\frac{\Gamma\bigl(\frac N2-\alpha\bigr)}{4^\alpha\,\pi^{N/2}\,\Gamma(\alpha)} .
\]
Moreover, $U^\alpha_q$ satisfies the two-sided bounds
\[
  (1-|q|)\,\frac{c_{N,\alpha}}{|x-y|^{N-2\alpha}}\le U^\alpha_q(x,y)\le(1+|q|)\,\frac{c_{N,\alpha}}{|x-y|^{N-2\alpha}}
\]
and the symmetry relation $w_q(x)\,U^\alpha_q(x,y)=w_q(y)\,U^\alpha_q(y,x)$.
\item If $N\le2\alpha$, that is, $N=1$ and $\alpha\ge\frac12$, then $\int_0^\infty G^\alpha_q(x,y,t)\dd t=\infty$ whenever $w_q(y)>0$. In particular, this holds for all $x\neq y$ if $|q|<1$.
\end{enumerate}
Consequently, if $N>2\alpha$, then for every measurable function $f\ge0$, with $T^\alpha(t)f$ defined by the kernel of Theorem~\ref{thm:kernel},
\[
  \int_0^\infty T^\alpha(t)f\dd t=U^\alpha_qf:=\int_{\RN}U^\alpha_q(\cdot,y)\,f(y)\dd y .
\]
\end{proposition}

\begin{proof}
(a) The potential density of the subordinator $\eta^\alpha$ is
\[
  \int_0^\infty\rho^\alpha_t(s)\dd t=\frac{s^{\alpha-1}}{\Gamma(\alpha)},\qquad s>0 .
\]
Indeed, by Tonelli's theorem, both sides have the Laplace transform $\int_0^\infty e^{-t\lambda^\alpha}\dd t=\lambda^{-\alpha}$; see also \cite[Chapter~5]{SSV12}. Now let $z\neq0$. By \eqref{eq:galpha} and Tonelli's theorem, we get
\[
  \int_0^\infty g^\alpha(z,t)\dd t=\frac1{\Gamma(\alpha)}\int_0^\infty(4\pi s)^{-\frac N2}e^{-\frac{|z|^2}{4s}}\,s^{\alpha-1}\dd s .
\]
Since $N>2\alpha$, the substitution $u=|z|^2/(4s)$ gives
\[
  \int_0^\infty g^\alpha(z,t)\dd t=\frac{(4\pi)^{-\frac N2}}{\Gamma(\alpha)}\Bigl(\frac{|z|^2}4\Bigr)^{\alpha-\frac N2}\Gamma\Bigl(\frac N2-\alpha\Bigr)=\frac{c_{N,\alpha}}{|z|^{N-2\alpha}} .
\]
We apply this with $z=x-y$ and $z=R(x,y)$, which do not vanish, since $|R(x,y)|\ge|x-y|>0$. Then \eqref{eq:Galpha} gives \eqref{eq:green}. The two-sided bounds follow by integrating Theorem~\ref{thm:kernel}(i) in $t$. The symmetry relation is proved as in Lemma~\ref{lem:weighted}(a), since $|R(x,y)|=|x-y|$ also when $x$ or $y$ lies on $S$.

(b) By \eqref{eq:Galpha} and scaling, we have, as $t\to\infty$,
\[
  t^{\frac N{2\alpha}}\,G^\alpha_q(x,y,t)=g^\alpha\bigl((x-y)t^{-\frac1{2\alpha}},1\bigr)-q\sgn(y_N)\,g^\alpha\bigl(R(x,y)\,t^{-\frac1{2\alpha}},1\bigr)\longrightarrow g^\alpha(0,1)\,w_q(y).
\]
Hence, if $w_q(y)>0$, then $G^\alpha_q(x,y,t)\ge\frac12g^\alpha(0,1)\,w_q(y)\,t^{-N/(2\alpha)}$ for all large $t$. Since $N\le2\alpha$, the right-hand side is not integrable at infinity.

Finally, the formula for $\int_0^\infty T^\alpha(t)f\dd t$ follows from the kernel representation and Tonelli's theorem.
\end{proof}

\begin{remark}\label{rem:green}
For $|q|<1$, $T^\alpha$ is thus transient, in the sense that its Green kernel is finite for all $x\ne y$, if and only if $N>2\alpha$, as is the fractional heat semigroup $e^{-t(-\Delta)^\alpha}$: the interface changes the Green kernel, but not the dichotomy between transience and recurrence. For $q=0$, \eqref{eq:green} is the Riesz kernel of $(-\Delta)^{-\alpha}$; for $q\ne0$, the second term is an image charge at the reflected point, with weight $-q\sgn(y_N)$. For $f\ge0$ we have $T^\alpha(t)U^\alpha_qf=\int_t^\infty T^\alpha(s)f\dd s\le U^\alpha_qf$, so every finite potential $U^\alpha_qf$ is $T^\alpha$-excessive.
\end{remark}

From now on, $|q|<1$, $\alpha\in(0,1)$, and all notions of Section~\ref{sec:prelim} refer to $L^2(m_q)$. Since $m_q$ and the Lebesgue measure have the same null sets, ``a.e.'' is unambiguous.

\begin{lemma}\label{lem:decay}
For every $h\in L^2(m_q)$, $\norm{T^\alpha(t)h}_{L^2(m_q)}\to0$ as $t\to\infty$.
\end{lemma}
\begin{proof}
By Theorem~\ref{thm:kernel}(i), we have $|T^\alpha(t)h|\le(1+|q|)\,g^\alpha(\cdot,t)*|h|$. By Plancherel's theorem,
\[
  \norm{g^\alpha(\cdot,t)*|h|}_{L^2}^2=(2\pi)^{-N}\int_{\RN}e^{-2t|\xi|^{2\alpha}}\bigl|\widehat{|h|}(\xi)\bigr|^2\dd\xi .
\]
The integrand is bounded by $|\widehat{|h|}|^2\in L^1$, and it tends to $0$ as $t\to\infty$ for every $\xi\neq0$. By dominated convergence, the right-hand side tends to $0$. Since the norms of $L^2(m_q)$ and $L^2(\RN)$ are equivalent, this proves the lemma.
\end{proof}

\begin{theorem}\label{thm:exit}
Let $h\in L^2_+(m_q)$ satisfy $T^\alpha(t)h\le h$ for all $t>0$. Then $h$ is a $T^\alpha$-potential, and the family
\begin{equation}\label{eq:psi}
  \psi_t:=-\int_0^\infty T(s)h\,\dot\rho^\alpha_t(s)\dd s=-\frac{\dd}{\dd t}T^\alpha(t)h=(-A)^\alpha T^\alpha(t)h,\qquad t>0,
\end{equation}
has the following properties.
\begin{enumerate}[label=\textup{(\alph*)}]
\item $\psi_t\in L^2_+(m_q)$ and $\norm{\psi_t}_{L^2(m_q)}\le\norm h_{L^2(m_q)}/(et)$.
\item $T^\alpha(s)\psi_t=\psi_{s+t}$ for all $s,t>0$.
\item For a.e.\ $x\in\RN$,
\begin{equation}\label{eq:psikernel}
  \psi_t(x)=\int_{\RN}\Psi_t(x,y)h(y)\dd y,\qquad\Psi_t(x,y):=-\partial_tG^\alpha_q(x,y,t)=-\int_0^\infty G_q(x,y,s)\,\dot\rho^\alpha_t(s)\dd s .
\end{equation}
\item $\int_t^\infty\psi_s\dd s=T^\alpha(t)h$ for every $t>0$, and
\[
  h=\int_0^\infty\psi_s\dd s ,
\]
where the integral converges in $L^2(m_q)$ as an improper Bochner integral and also pointwise a.e.
\item $\psi$ is the only $T^\alpha$-exit law with $h=\int_0^\infty\psi_s\dd s$ and $\int_t^\infty\psi_s\dd s\in L^2(m_q)$ for all $t>0$.
\end{enumerate}
In particular, \eqref{eq:psi} coincides with the formula of \cite[Theorem~2.3]{HM10} for $P=T$ and $\beta=\eta^\alpha$.
\end{theorem}

\begin{proof}
\emph{$h$ is a pseudo-potential.} Let $0<t<t'$. Since $T^\alpha(t'-t)h\le h$ and $T^\alpha(t)$ is positive, we have
\[
  T^\alpha(t')h=T^\alpha(t)T^\alpha(t'-t)h\le T^\alpha(t)h .
\]
Hence $t\mapsto T^\alpha(t)h$ is nonincreasing a.e.; since $T^\alpha(t)h$ is continuous on $\RN$ for every $t>0$ (Proposition~\ref{prop:interface}(c)), it is nonincreasing at every point of $\RN$. By Proposition~\ref{prop:basic}(5), $T^\alpha(t)h\to h$ in $L^2(m_q)$, hence a.e.\ along a sequence $t_n\to0$, and by monotonicity the convergence holds a.e.\ as $t\to0$. Since also $T^\alpha(t)h\le h$ and $T^\alpha(t)h\in L^2(m_q)$, the function $h$ is a $T^\alpha$-pseudo-potential. It is even a $T^\alpha$-potential, since $T^\alpha(t)h\in\Dom(\Aa)$ by Theorem~\ref{thm:generator}(b); compare \cite[Remark~2.4(1)]{HM10}. The three expressions in \eqref{eq:psi} coincide by Theorem~\ref{thm:generator}.

(a) Since $t\mapsto T^\alpha(t)h$ is nonincreasing a.e., its difference quotients are $\le0$ a.e. Therefore their $L^2$-limit $-\psi_t$ is $\le0$ a.e., that is, $\psi_t\ge0$. The norm bound follows from Theorem~\ref{thm:generator}(b).

(b) Since $T^\alpha(s)$ is bounded and $t\mapsto T^\alpha(t)h$ is differentiable, we get
\[
  T^\alpha(s)\psi_t=-T^\alpha(s)\frac{\dd}{\dd t}T^\alpha(t)h=-\frac{\dd}{\dd t}T^\alpha(t+s)h=\psi_{t+s}.
\]

(c) By Minkowski's inequality and Lemma~\ref{lem:stable}(d),
\[
  \Bigl\|\int_0^\infty T(s)|h|\,|\dot\rho^\alpha_t(s)|\dd s\Bigr\|_{L^2(m_q)}\le\norm h_{L^2(m_q)}\norm{\dot\rho^\alpha_t}_{L^1}=\frac{c_\alpha}t\,\norm h_{L^2(m_q)} .
\]
Hence the function $x\mapsto\int_0^\infty(T(s)|h|)(x)\,|\dot\rho^\alpha_t(s)|\dd s$ is finite a.e., that is,
\[
  \int_0^\infty\!\!\int_{\RN}G_q(x,y,s)|h(y)|\,|\dot\rho^\alpha_t(s)|\dd y\dd s<\infty\qquad\text{for a.e. }x .
\]
Therefore Fubini's theorem applies, and together with \eqref{eq:dtG} it gives \eqref{eq:psikernel}.

(d) Let $0<t<r<\infty$. By the fundamental theorem of calculus in $L^2(m_q)$,
\[
  \int_t^r\psi_s\dd s=T^\alpha(t)h-T^\alpha(r)h .
\]
Letting $r\to\infty$ and using Lemma~\ref{lem:decay}, we get $\int_t^\infty\psi_s\dd s=T^\alpha(t)h$. Then, letting $t\to0$ and using strong continuity, we obtain $h=\int_0^\infty\psi_s\dd s$ in $L^2(m_q)$. Since $\psi_s\ge0$, the a.e.\ version follows from the monotone convergence theorem, applied to a jointly measurable version of $(s,x)\mapsto\psi_s(x)$; such a version is provided by \eqref{eq:psikernel}.

(e) Let $\varphi$ be another such exit law. Since $T^\alpha$ is a sub-Markovian contraction semigroup on $L^2(m_q)$, \cite[Proposition~1.1]{HM10} applies. Hence $\varphi_t=-\Aa T^\alpha(t)h=\psi_t$.
\end{proof}

\begin{proposition}\label{prop:scope}
Let $|q|<1$ and $\alpha\in(0,1)$.
\begin{enumerate}[label=\textup{(\alph*)}]
\item If $N\le4\alpha$ and $h\in L^2_+(m_q)$ satisfies $T^\alpha(t)h\le h$ for all $t>0$, then $h=0$.
\item If $N>4\alpha$ and $0\neq f\in L^1_+(\RN)\cap L^\infty(\RN)$, then $h:=U^\alpha_qf$ is a nonzero element of $L^2_+(m_q)$ with $T^\alpha(t)h\le h$ for all $t>0$.
\end{enumerate}
Hence nonzero functions $h$ as in Theorem~\ref{thm:exit} exist if and only if $N>4\alpha$.
\end{proposition}

\begin{proof}
(a) Let $h\neq0$ be as in (a), and let $\psi$ be its exit law (Theorem~\ref{thm:exit}). Since $h=\int_0^\infty\psi_s\dd s$ and $\psi_s\ge0$, there is $\tau>0$ with $\psi_\tau\neq0$. Choose $\rho,\varepsilon>0$ such that $E:=\{y:|y|\le\rho,\ \psi_\tau(y)\ge\varepsilon\}$ has positive measure, and fix $t>\tau$. By Theorem~\ref{thm:exit}(b) and (d) and Tonelli's theorem,
\[
  T^\alpha(t)h=\int_t^\infty T^\alpha(u-\tau)\psi_\tau\dd u\ge\varepsilon\int_E\int_{t-\tau}^\infty G^\alpha_q(\cdot,y,r)\dd r\dd y\qquad\text{a.e.}
\]
Let $|x|\ge\max\bigl(2\rho,(t-\tau)^{1/(2\alpha)}\bigr)$ and $y\in E$. Then $|x-y|\le\frac32|x|$, so Theorem~\ref{thm:kernel}(i) gives $G^\alpha_q(x,y,r)\ge(1-|q|)\kappa_1r^{-N/(2\alpha)}$ for $r\ge(\frac32|x|)^{2\alpha}$, and $(\frac32|x|)^{2\alpha}\ge t-\tau$. If $N\le2\alpha$, the integral in $r$ diverges, so $T^\alpha(t)h=\infty$ on a set of infinite measure, which contradicts $T^\alpha(t)h\in L^2(m_q)$. If $2\alpha<N\le4\alpha$, we get
\[
  T^\alpha(t)h(x)\ge\varepsilon\,|E|\,(1-|q|)\,\kappa_1\,\frac{2\alpha}{N-2\alpha}\Bigl(\frac32|x|\Bigr)^{2\alpha-N}
\]
for all large $|x|$. Since $2(N-2\alpha)\le N$, the right-hand side is not square integrable at infinity, which again contradicts $T^\alpha(t)h\in L^2(m_q)$.

(b) By Proposition~\ref{prop:green}(a), $0\le h\le(1+|q|)\,c_{N,\alpha}\,k*f$ with $k(z)=|z|^{2\alpha-N}$. Write $k=k\mathbf 1_{\{|z|\le1\}}+k\mathbf 1_{\{|z|>1\}}$. The first part is integrable and $f\in L^2$, and the second part is square integrable because $2(N-2\alpha)>N$, while $f\in L^1$. By Young's inequality, $h\in L^2(\RN)=L^2(m_q)$. Moreover, $T^\alpha(t)h=\int_t^\infty T^\alpha(s)f\dd s\le h$ by Tonelli's theorem and Theorem~\ref{thm:kernel}(v), and $h>0$ because $U^\alpha_q>0$.
\end{proof}

\begin{remark}\label{rem:whyL2}
For $2\alpha<N\le4\alpha$, Theorem~\ref{thm:exit} is therefore empty, and the exit laws of the potentials of Proposition~\ref{prop:green} are given by Theorem~\ref{thm:exitpw} below. The $L^2(m_q)$ framework gives information that the pointwise theory does not: the identity $\psi_t=(-A)^\alpha T^\alpha(t)h$, the bound $\norm{\psi_t}\le\norm h/(et)$, and the expression $(-A)^\alpha T(t)h$ for the $T$-exit law in Corollary~\ref{cor:subexit}.
\end{remark}

\begin{remark}\label{rem:signed}
The kernel $\Psi_t$ is signed; for $\alpha=\frac12$ and $q=0$ it is negative when $|x-y|>\sqrt N\,t$ (Proposition~\ref{prop:half}). The positivity of $\psi_t$ comes from the excessivity of $h$.
\end{remark}

\begin{corollary}\label{cor:subexit}
Let $h$ be as in Theorem~\ref{thm:exit}, and let $\varphi_t:=(-A)^\alpha T(t)h$ for $t>0$. Then $\varphi$ is a $T$-exit law, and the exit law $\psi$ of Theorem~\ref{thm:exit} is its subordinate by $\eta^\alpha$ in the sense of \cite{MeM10}:
\[
  \psi_t=\int_0^\infty\varphi_s\,\eta^\alpha_t(\dd s),\qquad t>0,
\]
where the integral is a Bochner integral in $L^2(m_q)$. Moreover, $\varphi$ is the only $T$-exit law $\tilde\varphi$ such that $\int_0^\infty\norm{\tilde\varphi_s}\,\eta^\alpha_t(\dd s)<\infty$ and $\psi_t=\int_0^\infty\tilde\varphi_s\,\eta^\alpha_t(\dd s)$ for all $t>0$.
\end{corollary}

\begin{proof}
\emph{$\varphi$ is a $T$-exit law.} Fix $t>0$. Since $T^\alpha(s)$ commutes with $T(t)$ and $T^\alpha(s)h\le h$, we have
\[
  T^\alpha(s)T(t)h=T(t)T^\alpha(s)h\le T(t)h,\qquad s>0 .
\]
Hence the difference quotients $s^{-1}\bigl(T(t)h-T^\alpha(s)T(t)h\bigr)$ are nonnegative. Since $T(t)h\in\Dom(A)\subset\Dom((-A)^\alpha)$, they converge in $L^2(m_q)$ to $(-A)^\alpha T(t)h=\varphi_t$ as $s\downarrow0$, so $\varphi_t\in L^2_+(m_q)$. As $T(s)$ commutes with $(-A)^\alpha$, we also have $T(s)\varphi_t=\varphi_{s+t}$.

\emph{Subordination.} By the spectral theorem,
\[
  \norm{\varphi_s}\le\sup_{\lambda\ge0}\lambda^\alpha e^{-s\lambda}\,\norm h=\Bigl(\frac{\alpha}{es}\Bigr)^\alpha\norm h,\qquad s>0 ,
\]
and $\int_0^\infty s^{-\alpha}\rho^\alpha_t(s)\dd s<\infty$ by Lemma~\ref{lem:stable}(b). Hence $s\mapsto\varphi_s$ is Bochner integrable with respect to $\eta^\alpha_t$. Since $(-A)^\alpha$ is closed, we obtain
\[
  \int_0^\infty\varphi_s\,\rho^\alpha_t(s)\dd s=(-A)^\alpha\int_0^\infty T(s)h\,\rho^\alpha_t(s)\dd s=(-A)^\alpha T^\alpha(t)h=\psi_t .
\]

\emph{Uniqueness.} Let $\tilde\varphi$ be as in the statement, and let $d_s:=\varphi_s-\tilde\varphi_s$. By the exit equation, $T(r)d_s=d_{s+r}=T(s)d_r$ for $r,s>0$. Therefore, for $r,t>0$,
\[
  0=T(r)\int_0^\infty d_s\,\rho^\alpha_t(s)\dd s=\int_0^\infty T(s)d_r\,\rho^\alpha_t(s)\dd s=T^\alpha(t)d_r .
\]
Letting $t\to0$, we obtain $d_r=0$ for every $r>0$.
\end{proof}

For subordinators without drift, Hmissi and Maaouia \cite{HMa11} proved that a $P^\beta$-exit law $\psi$ is the subordinate of a unique $P$-exit law if and only if $P_tu\in\Dom(\mathcal A_{P,\beta})$ for all $t>0$, where $\mathcal A_{P,\beta}$ is the generator of $P^\beta$ and $u=\int_0^\infty e^{-s}\psi_s\dd s$. For the exit law $\psi$ of Theorem~\ref{thm:exit} this condition holds, since $T(t)u\in\Dom(A)\subset\Dom((-A)^\alpha)$, so the existence and uniqueness in Corollary~\ref{cor:subexit} also follow from their criterion. The corollary identifies the $T$-exit law explicitly as $(-A)^\alpha T(t)h$.

\begin{remark}\label{rem:abstract}
The proofs of Theorem~\ref{thm:exit}(a), (b), (d), (e) and of Corollary~\ref{cor:subexit} use only that $T$ is a symmetric sub-Markovian contraction semigroup on $L^2(m_q)$ and that $T^\alpha(t)h\to0$ as $t\to\infty$. They hold for every such semigroup $P$ on a space $L^2(m)$ and every $h\in L^2_+(m)$ with $P^\alpha_th\le h$ and $P^\alpha_th\to0$; by the spectral theorem, the last condition means that $h$ is orthogonal to the kernel of the generator.
\end{remark}

\subsection{Exit laws of all potentials}
We now treat all potentials, including those with $2\alpha<N\le4\alpha$, by a pointwise argument, which uses the kernel bounds of Lemma~\ref{lem:grad} in place of the spectral theorem. For a measurable function $h\ge0$, we set
\[
  T^\alpha(t)h(x):=\int_{\RN}G^\alpha_q(x,y,t)h(y)\dd y\in[0,\infty] .
\]

\begin{definition}\label{def:purely}
Let $|q|<1$. A measurable function $h\colon\RN\to[0,\infty]$ is \emph{purely excessive} for $T^\alpha$ if $h<\infty$ a.e.\ and
\begin{enumerate}[label=\textup{(E\arabic*)}]
\item $T^\alpha(t)h\le h$ a.e.\ for every $t>0$;
\item $T^\alpha(t)h\to h$ a.e.\ as $t\downarrow0$;
\item $T^\alpha(t)h\to0$ a.e.\ as $t\to\infty$.
\end{enumerate}
A \emph{measurable exit law} of $T^\alpha$ is a measurable function $\varphi\colon(0,\infty)\times\RN\to[0,\infty]$ such that $T^\alpha(s)\varphi_t=\varphi_{s+t}$ a.e.\ for all $s,t>0$.
\end{definition}

Conditions (E1)--(E2) say that $h$ is excessive, and (E3) that it is purely excessive, in the sense of potential theory \cite{DM87}. The existence and uniqueness of the exit law in parts (d) and (e) of the next theorem are known \cite{Hm92}, since $T^\alpha(t)$ has a density with respect to the invariant measure $m_q$; the direct proof given here also yields the formula \eqref{eq:psipw}, the regularity in $t$ and the bound in (b).

\begin{theorem}\label{thm:exitpw}
Let $|q|<1$, $\alpha\in(0,1)$, and let $h$ be purely excessive for $T^\alpha$. Then there is a null set $Z\subset\RN$ such that:
\begin{enumerate}[label=\textup{(\alph*)}]
\item for $x\notin Z$, the function $t\mapsto T^\alpha(t)h(x)$ is finite, nonincreasing and of class $C^1$ on $(0,\infty)$;
\item for $x\notin Z$ and $t>0$, the integral
\begin{equation}\label{eq:psipw}
  \psi_t(x):=\int_{\RN}\Psi_t(x,y)\,h(y)\dd y,\qquad\Psi_t(x,y)=-\partial_tG^\alpha_q(x,y,t),
\end{equation}
converges absolutely, $\psi_t(x)=-\partial_tT^\alpha(t)h(x)$, and $0\le\psi_t(x)\le C_1\,t^{-1}\,T^\alpha(t)h(x)$, with $C_1$ as in Lemma~\ref{lem:grad};
\item $T^\alpha(s)\psi_t(x)=\psi_{s+t}(x)$ for all $s,t>0$ and $x\notin Z$;
\item $\int_t^\infty\psi_s\dd s=T^\alpha(t)h$ a.e.\ for every $t>0$, and $h=\int_0^\infty\psi_s\dd s$ a.e.;
\item if $\varphi$ is a measurable exit law with $\int_0^\infty\varphi_s\dd s=h$ a.e., then $\varphi_t=\psi_t$ a.e.\ for every $t>0$;
\item if $N\le2\alpha$, then $h=0$ a.e.
\end{enumerate}
If, in addition, $h\in L^2(m_q)$, then $h$ satisfies the assumptions of Theorem~\ref{thm:exit}, and the two exit laws coincide.
\end{theorem}

\begin{proof}
(a) Since $T^\alpha(1/n)h\le h<\infty$ a.e., the set $Z_0:=S\cup\bigcup_{n\ge1}\{T^\alpha(1/n)h=\infty\}$ is null. For $0<s<t$ and $x\notin S$, Theorem~\ref{thm:kernel}(v), Tonelli's theorem and (E1) give
\[
  T^\alpha(t)h(x)=\int_{\RN}G^\alpha_q(x,z,s)\,T^\alpha(t-s)h(z)\dd z\le T^\alpha(s)h(x).
\]
Hence, for $x\notin Z_0$, $t\mapsto T^\alpha(t)h(x)$ is nonincreasing and finite on $(0,\infty)$. Fix $x\notin Z_0$ and $t>0$. For $t'\in[t/2,2t]$, Lemma~\ref{lem:grad}(c)--(d) give
\[
  |\partial_{t'}G^\alpha_q(x,y,t')|\le\frac{C_1}{t'}\,G^\alpha_q(x,y,t')\le\frac{2C_1C_2}{t}\,G^\alpha_q(x,y,t/2),
\]
and $\int_{\RN}G^\alpha_q(x,y,t/2)h(y)\dd y=T^\alpha(t/2)h(x)<\infty$. By the mean value theorem and dominated convergence, $t\mapsto T^\alpha(t)h(x)$ is differentiable, with derivative $\int_{\RN}\partial_tG^\alpha_q(x,y,t)h(y)\dd y$, and this derivative is continuous in $t$ by Theorem~\ref{thm:kernel}(vi) and the same domination.

(b) The first two claims were shown in (a), the monotonicity in (a) gives $\psi_t(x)\ge0$, and Lemma~\ref{lem:grad}(c) gives the upper bound.

(c) Let $x\notin Z_0$ and $s,t>0$. By Theorem~\ref{thm:kernel}(v) and Tonelli's theorem,
\[
  T^\alpha(s+t')h(x)=\int_{\RN}G^\alpha_q(x,z,s)\,T^\alpha(t')h(z)\dd z,\qquad t'>0 .
\]
For $t'\in[t/2,2t]$ and $z\notin Z_0$, (b) and the monotonicity in (a) give
\[
  |\partial_{t'}T^\alpha(t')h(z)|=\psi_{t'}(z)\le\frac{2C_1}t\,T^\alpha(t/2)h(z),
\]
and $\int_{\RN}G^\alpha_q(x,z,s)\,T^\alpha(t/2)h(z)\dd z=T^\alpha(s+t/2)h(x)<\infty$. Differentiating under the integral sign at $t'=t$, we obtain $\psi_{s+t}(x)=\int_{\RN}G^\alpha_q(x,z,s)\psi_t(z)\dd z=T^\alpha(s)\psi_t(x)$.

(d) For $x\notin Z_0$ and $0<t<r$, the fundamental theorem of calculus gives $\int_t^r\psi_u(x)\dd u=T^\alpha(t)h(x)-T^\alpha(r)h(x)$. Letting $r\to\infty$ and using (E3), and then letting $t\downarrow0$ and using (E2) and monotone convergence, we obtain (d). Let $Z$ be the union of $Z_0$ and of the null sets in (E2) and (E3).

(e) Let $\varphi$ be as in (e), and fix $t>0$. By Tonelli's theorem, $T^\alpha(t)h(x)=\int_0^\infty T^\alpha(t)\varphi_s(x)\dd s$ for every $x$. For each $s$, $T^\alpha(t)\varphi_s=\varphi_{s+t}$ a.e.; since $(s,x)\mapsto T^\alpha(t)\varphi_s(x)$ is measurable, Fubini's theorem shows that, for a.e.\ $x$, this identity holds for a.e.\ $s$. Hence $\int_t^\infty\varphi_u\dd u=T^\alpha(t)h=\int_t^\infty\psi_u\dd u$ a.e., by (d). Taking $t$ rational, we find a null set $Z_1$ such that, for $x\notin Z\cup Z_1$, both sides are finite for all rational $t>0$, and hence, being monotone and continuous in $t$, equal for all $t>0$. Thus, for such $x$, the functions $u\mapsto\varphi_u(x)$ and $u\mapsto\psi_u(x)$ have the same integrals over all intervals $(t,\infty)$, so they coincide for a.e.\ $u$. By Fubini's theorem, $\varphi_u=\psi_u$ a.e.\ for a.e.\ $u>0$. Finally, given $t>0$, choose such a $u<t$; then $\varphi_t=T^\alpha(t-u)\varphi_u=T^\alpha(t-u)\psi_u=\psi_t$ a.e., by (c).

(f) Suppose that $N\le2\alpha$ and $h\neq0$. By (d), there is $\tau>0$ with $\psi_\tau\neq0$. As in the proof of Proposition~\ref{prop:scope}(a), (c) and (d) give $T^\alpha(t)h=\infty$ on $\{|x|\ge R\}$ for some $R$ and $t>\tau$, which contradicts (a).

Finally, if $h\in L^2(m_q)$, then (E1) is the assumption of Theorem~\ref{thm:exit}, and \eqref{eq:psikernel} is \eqref{eq:psipw}, so the two exit laws coincide.
\end{proof}

Conversely, every $h\in L^2_+(m_q)$ with $T^\alpha(t)h\le h$ for all $t>0$ is purely excessive: (E2) was shown in the proof of Theorem~\ref{thm:exit}, and (E3) follows from Lemma~\ref{lem:decay}, since $t\mapsto T^\alpha(t)h$ is nonincreasing. So Theorem~\ref{thm:exitpw} contains the representation part of Theorem~\ref{thm:exit}.

\begin{corollary}\label{cor:greenexit}
Let $|q|<1$ and $N>2\alpha$, and let $\mu$ be a finite positive measure on $\RN$ with $\mu(S)=0$. Then $h:=U^\alpha_q\mu:=\int_{\RN}U^\alpha_q(\cdot,y)\,\mu(\dd y)$ is purely excessive, and its exit law is
\[
  \psi_t(x)=\int_{\RN}G^\alpha_q(x,y,t)\,\mu(\dd y),\qquad t>0 .
\]
In particular, for $f\in L^1_+(\RN)$, the exit law of the Green potential $U^\alpha_qf$ is the orbit $(T^\alpha(t)f)_{t>0}$, and for $y\notin S$, the exit law of the Green function $U^\alpha_q(\cdot,y)$ is $(G^\alpha_q(\cdot,y,t))_{t>0}$.
\end{corollary}

\begin{proof}
Let $\varphi_t(x):=\int_{\RN}G^\alpha_q(x,y,t)\,\mu(\dd y)$. By Tonelli's theorem and Theorem~\ref{thm:kernel}(v), $T^\alpha(s)\varphi_t=\varphi_{s+t}$, and by Proposition~\ref{prop:green}, $h=\int_0^\infty\varphi_s\dd s$. For $R>0$, the upper bound of Proposition~\ref{prop:green}(a) and the fact that $|\cdot|^{2\alpha-N}$ is radially decreasing give
\[
  \int_{\{|x|<R\}}h\dd x\le(1+|q|)\,c_{N,\alpha}\,\mu(\RN)\int_{\{|x|<R\}}|x|^{2\alpha-N}\dd x<\infty,
\]
so $h<\infty$ a.e. Next, $T^\alpha(t)h=\int_t^\infty\varphi_s\dd s$ by Tonelli's theorem. This gives (E1), it gives (E2) by monotone convergence, and it gives (E3) wherever $h<\infty$. Hence $h$ is purely excessive, $\varphi$ is a measurable exit law with integral $h$, and Theorem~\ref{thm:exitpw}(e) gives $\psi=\varphi$.
\end{proof}

\begin{remark}\label{rem:L2vspw}
Let $N>2\alpha$ and $0\neq f\in L^1_+(\RN)$. If $N>4\alpha$, Theorem~\ref{thm:kernel}(vii) with $p=1$ and $r=2$ gives $\norm{T^\alpha(s)f}_{L^2}\le C\,s^{-N/(4\alpha)}\norm f_{L^1}$, so $T^\alpha(t)U^\alpha_qf=\int_t^\infty T^\alpha(s)f\dd s\in L^2(m_q)$ for $t>0$. Thus $U^\alpha_qf$ is a $T^\alpha$-pseudo-potential, and by the uniqueness in \cite[Theorem~2.3]{HM10}, the exit law of Corollary~\ref{cor:greenexit} is also its exit law in the sense of that paper. Likewise, the Green function $U^\alpha_q(\cdot,y)$, $y\notin S$, is a $T^\alpha$-pseudo-potential, although it is not in $L^2(m_q)$, since $|x-y|^{2(2\alpha-N)}$ is not integrable near $y$. If $2\alpha<N\le4\alpha$, the argument of Proposition~\ref{prop:scope}(a), applied to the exit laws $T^\alpha(s)f$ and $G^\alpha_q(\cdot,y,s)$, shows that neither $U^\alpha_qf$ nor $U^\alpha_q(\cdot,y)$ is a pseudo-potential in the sense of \cite{HM10}; Corollary~\ref{cor:greenexit} still gives their exit laws.
\end{remark}

\section{Special cases and examples}\label{sec:examples}
\subsection{The index \texorpdfstring{$\alpha=\tfrac12$}{alpha=1/2}: explicit formulas}
For $\alpha=\frac12$, the kernel $g^{1/2}$ is the Poisson kernel of the half-space,
\[
  g^{1/2}(z,t)=a_N\frac{t}{(t^2+|z|^2)^{\frac{N+1}2}},\qquad a_N=\frac{\Gamma(\frac{N+1}2)}{\pi^{\frac{N+1}2}} .
\]

\begin{proposition}\label{prop:half}
Let $\alpha=\frac12$, $|q|\le1$, and $r=|x-y|$, $\varrho=|R(x,y)|$. Then
\begin{align*}
  G^{1/2}_q(x,y,t)&=a_N\,t\Bigl[(t^2+r^2)^{-\frac{N+1}2}-q\sgn(y_N)\,(t^2+\varrho^2)^{-\frac{N+1}2}\Bigr],\\
  \Psi_t(x,y)&=a_N\Bigl[\frac{Nt^2-r^2}{(t^2+r^2)^{\frac{N+3}2}}-q\sgn(y_N)\,\frac{Nt^2-\varrho^2}{(t^2+\varrho^2)^{\frac{N+3}2}}\Bigr].
\end{align*}
The backward mass is $\int_{\RN}G^{1/2}_q(x,y,t)\dd x=1-q\sgn(y_N)\bigl(1-\frac2\pi\arctan\frac{|y_N|}t\bigr)$.
\end{proposition}
\begin{proof}
The first formula follows from \eqref{eq:Galpha} and the Poisson kernel. For the second one, we use $\Psi_t=-\partial_tG^{1/2}_q$ and the identity
\[
  -\partial_t\Bigl[t\,(t^2+r^2)^{-\frac{N+1}2}\Bigr]=(Nt^2-r^2)(t^2+r^2)^{-\frac{N+3}2}.
\]
For the mass, we use Theorem~\ref{thm:kernel}(iii). Since $g^{1/2}_1(r,t)=\frac{t}{\pi(t^2+r^2)}$, we obtain
\[
  \Phi^{1/2}_t(a)=\frac2\pi\int_a^\infty\frac{t\dd r}{t^2+r^2}=1-\frac2\pi\arctan\frac at .
\]
\end{proof}

By (P3) and Proposition~\ref{prop:half}, the backward masses of $G_q$ and $G^{1/2}_q$ both jump at $y_N=0$ from $1+q$ to $1-q$. For the subordinated kernel, the interface acts at much larger distances: the defect $|1-\int G^{1/2}_q\dd x|$ decays like $|y_N|^{-1}$, while for $G_q$ it decays like a Gaussian. For general $\alpha$, Theorem~\ref{thm:kernel}(iii) and \eqref{eq:BG} for $N=1$ show that the defect $|q|\,\Phi^\alpha_t(|y_N|)$ is of order $|y_N|^{-2\alpha}$.

\subsection{The one-dimensional case and the subordinated skew Brownian motion}\label{subsec:Y}
For $N=1$, the kernel \eqref{eq:Gq} is the transition density of the skew Brownian motion $Z_t=Z_0+\sqrt2B_t+(2p-1)L^0_t(Z)$ with skewness parameter $p=\frac{1-q}2$ \cite[Remark~2.12]{MM26a}, where $L^0_t(Z)$ is the symmetric local time of $Z$ at $0$ \cite{HS81,Lej06}. Let $(\eta^\alpha_t)_{t\ge0}$ also denote an increasing L\'evy process, independent of $Z$, whose law at time $t$ is the measure $\eta^\alpha_t$ of Section~\ref{sec:prelim}. Then $Y_t:=Z_{\eta^\alpha_t}$ is a pure-jump Markov process with transition density $G^\alpha_q$. We call $Y$ the \emph{stable-subordinated skew Brownian motion}.

\begin{remark}\label{rem:jumps}
The same construction, with the multidimensional skew Brownian motion of Section~\ref{sec:prelim} in place of $Z$, gives in every dimension a pure-jump Markov process $Y$ with transition density $G^\alpha_q$. By \^Okura's formula for the Dirichlet form of a subordinate symmetric semigroup \cite{Oku02}, and since $T$ is symmetric and conservative on $L^2(m_q)$, the Dirichlet form of $T^\alpha$ on $L^2(m_q)$ has no local part and no killing part \cite{FOT11}:
\[
  \mathcal E_\alpha(u,u)=\frac12\int_{\RN}\!\int_{\RN}\bigl(u(x)-u(y)\bigr)^2\,w_q(x)J_q(x,y)\dd x\dd y,
\]
where $J_q(x,y):=\int_0^\infty G_q(x,y,s)\,\nu_\alpha(\dd s)$. By \eqref{eq:Gq} and the substitution $\sigma=|z|^2/(4s)$, as in the proof of Proposition~\ref{prop:green},
\[
  J_q(x,y)=j_{N,\alpha}\Bigl[\frac1{|x-y|^{N+2\alpha}}-\frac{q\sgn(y_N)}{|R(x,y)|^{N+2\alpha}}\Bigr],\qquad j_{N,\alpha}:=\frac{\alpha\,4^\alpha\,\Gamma(\frac N2+\alpha)}{\pi^{N/2}\,\Gamma(1-\alpha)} .
\]
For $q=0$, $J_0$ is the jump kernel of $-(-\Delta)^\alpha$ \cite{Kwa17}. For $x$ and $y$ on opposite sides of $S$, $J_q(x,y)=w_q(y)\,j_{N,\alpha}|x-y|^{-N-2\alpha}$. Thus the interface acts on $Y$ only through the intensity of its jumps, and not through a local time on $S$. This is the main difference with the skew stable L\'evy process of \cite{IP23}, whose asymmetry is carried by a local time at the interface.
\end{remark}

\section{Concluding remarks and open problems}\label{sec:concl}
Stable subordination preserves the explicit structure of the skew Brownian kernel and its transmission condition across $S$, and the weighted space $L^2(m_q)$ makes the exit-law theory of \cite{HM10} applicable. This $L^2$ theory has nonzero content only when $N>4\alpha$, while the kernel bounds give an explicit exit-law representation of all potentials in every transient dimension $N>2\alpha$. Two questions remain open.
\begin{enumerate}[leftmargin=1.8em]
\item \emph{Random time changes.} It remains to study, for $N\le2\alpha$, the Ces\`aro asymptotics of the equations with general fractional time derivatives obtained from $T^\alpha$ by random time changes, as in \cite{AAAMM25,KKdS20,KKdS21,MM26b}. The semigroup $T^\alpha$ conserves the weighted mass $M_q(h):=\int_{\RN}h\dd m_q$ of $h\in L^1(\RN)$, by Theorem~\ref{thm:kernel}(iv), and we expect the interface to enter these asymptotics only through $M_q(h)$. For $N>2\alpha$ and bounded $h\ge0$, the argument of \cite{MM26b} applies directly, and the interface enters through the potential $U^\alpha_qh(x)=\int_0^\infty T^\alpha(t)h(x)\dd t$.
\item \emph{Inverse subordinators.} If $\eta^\alpha$ is replaced by its inverse, the skew Brownian semigroup leads to the time-fractional equation $\partial^\alpha_tu=Lu$ with the Caputo derivative. Its kernel $\int_0^\infty G_q(x,y,s)\,f^\alpha_t(s)\dd s$, where $f^\alpha_t$ is the density of the inverse stable subordinator at time $t$, given by the Mainardi function, is again explicit. However, the solution operators no longer form a semigroup, so the exit-law theory of Section~\ref{sec:exit} does not apply directly. An analogue of Theorems~\ref{thm:exit} and~\ref{thm:exitpw} in this setting is open.
\end{enumerate}

\section*{Acknowledgments}
The author is grateful to Professor Mohamed Hmissi. The many recommendations and references received from him in earlier years were of great help in writing this paper.

\section*{Declarations}
\noindent\textbf{Funding.} This research received no external funding.

\noindent\textbf{Competing interests.} The author declares no competing interests.

\noindent\textbf{Data availability.} Not applicable.


\end{document}